\documentclass[12pt,reqno]{amsart}       
\usepackage{txfonts}
\usepackage{amssymb}
\usepackage{eucal}
\usepackage{graphicx}
\usepackage{amsmath}
\usepackage{mathrsfs}
\usepackage{amscd}
\usepackage[all]{xy}           
\usepackage{amsfonts,latexsym}
\usepackage{xspace}
\usepackage{epsfig}
\usepackage{float}
\usepackage{color}
\usepackage{fancybox}
\usepackage{colordvi}
\usepackage{multicol}
\usepackage{colordvi}
\usepackage{tikz}
\usepackage{tikz-cd}
\usetikzlibrary{trees,positioning,calc}
\usepackage{wasysym}
\ifpdf
  \usepackage[colorlinks,final,backref=page,hyperindex]{hyperref}
\else
  \usepackage[colorlinks,final,backref=page,hyperindex,hypertex]{hyperref}
\fi
\usepackage{enumerate}

\newcommand{\nc}{\newcommand}
\newcommand{\delete}[1]{}	

\nc{\mlabel}[1]{\label{#1}}  
\nc{\mcite}[1]{\cite{#1}}  
\nc{\mref}[1]{\ref{#1}}  
\nc{\meqref}[1]{\eqref{#1}} %
\nc{\mbibitem}[1]{\bibitem{#1}} 

\delete{
\nc{\mlabel}[1]{\label{#1}  
{\hfill \hspace{1cm}{\small\tt{{\ }\hfill(#1)}}}}
\nc{\mcite}[1]{\cite{#1}{\small{\tt{{\ }(#1)}}}}  
\nc{\mref}[1]{\ref{#1}{{\tt{{\ }(#1)}}}}  
\nc{\meqref}[1]{\eqref{#1}{{\tt{{\ }(#1)}}}}  
\nc{\mbibitem}[1]{\bibitem[\bf #1]{#1}} 
}

\newtheorem{theorem}{Theorem}[section]
\newtheorem{lemma}[theorem]{Lemma}

\newtheorem{proposition}[theorem]{Proposition}

\theoremstyle{definition}
\newtheorem{definition}[theorem]{Definition}
\newtheorem{example}[theorem]{Example}

\newtheorem{remark}[theorem]{Remark}

\nc{\tred}[1]{\textcolor{red}{#1}}
\nc{\tblue}[1]{\textcolor{blue}{#1}}
\nc{\tgreen}[1]{\textcolor{green}{#1}}
\nc{\tpurple}[1]{\textcolor{purple}{#1}}
\nc{\btred}[1]{\textcolor{red}{\bf #1}}
\nc{\btblue}[1]{\textcolor{blue}{\bf #1}}
\nc{\btgreen}[1]{\textcolor{green}{\bf #1}}
\nc{\btpurple}[1]{\textcolor{purple}{\bf #1}}
\nc{\NN}{{\mathbb N}}
\nc{\ncsha}{{\mbox{\cyr X}^{\mathrm NC}}} \nc{\ncshao}{{\mbox{\cyr
X}^{\mathrm NC}_0}}

\newcommand{\efootnote}[1]{}

\nc{\ot}{\otimes}

\nc{\sha}{{\mbox{\cyr X}}}  
\nc{\ssha}{{\mbox{\cyrs X}}} 
\nc{\shpr}{\diamond}    
\nc{\shp}{\ast} \nc{\shplus}{\shpr^+}

\nc{\mmbox}[1]{\mbox{\ #1\ }} \nc{\dep}{\mrm{dep}}

\nc{\rchar}{\mrm{char}} \nc{\End}{\mrm{End}} \nc{\Fil}{\mrm{Fil}}
\nc{\id}{\mathrm{id}}	\nc{\Id}{\mathrm{Id}}
\nc{\Mor}{Mor\xspace}
\nc{\mzv}{MZV\xspace}
\nc{\mzvs}{MZVs\xspace} \nc{\Hom}{\mrm{Hom}}
\nc{\im}{\mrm{im}} \nc{\incl}{\mrm{incl}} \nc{\map}{\mrm{Map}}
\nc{\mchar}{\rm char} \nc{\nz}{\rm NZ} \nc{\supp}{\mathrm Supp}

\nc{\Alg}{\mathbf{Alg}} \nc{\Bax}{\mathbf{Bax}} \nc{\bff}{\mathbf f}
\nc{\bfk}{{\bf k}} \nc{\bfone}{{\bf 1}} \nc{\bfx}{\mathbf x}
\nc{\bfy}{\mathbf y}
\nc{\base}[1]{\bfone^{\otimes ({#1}+1)}} 
\nc{\Cat}{\mathbf{Cat}}

\nc{\detail}{\marginpar{\bf More detail}
    \noindent{\bf Need more detail!}
    \svp}
\nc{\Int}{\mathbf{Int}} \nc{\Mon}{\mathbf{Mon}}
\nc{\rbtm}{{shuffle }} \nc{\rbto}{{Rota--Baxter }}
\nc{\remarks}{\noindent{\bf Remarks: }} \nc{\Rings}{\mathbf{Rings}}
\nc{\Sets}{\mathbf{Sets}} \nc{\wtot}{\widetilde{\odot}}
\nc{\wast}{\widetilde{\ast}} \nc{\bodot}{\bar{\odot}}
\nc{\bast}{\bar{\ast}} \nc{\hodot}[1]{\odot^{#1}}
\nc{\hast}[1]{\ast^{#1}} \nc{\mal}{\mathcal{O}}
\nc{\tet}{\tilde{\ast}} \nc{\teot}{\tilde{\odot}}
\nc{\oex}{\overline{x}} \nc{\oey}{\overline{y}}
\nc{\oez}{\overline{z}} \nc{\oef}{\overline{f}}
\nc{\oea}{\overline{a}} \nc{\oeb}{\overline{b}}
\nc{\weast}[1]{\widetilde{\ast}^{#1}}
\nc{\weodot}[1]{\widetilde{\odot}^{#1}} \nc{\hstar}[1]{\star^{#1}}
\nc{\lae}{\langle} \nc{\rae}{\rangle}
\nc{\lf}{\lfloor}
\nc{\rf}{\rfloor}

\nc{\dfgen}{V} \nc{\dfrel}{R}
\nc{\dfgenb}{\vec{v}} \nc{\dfrelb}{\vec{r}}
\nc{\dfgene}{v} \nc{\dfrele}{r}

\nc{\dftimes}{\blacksquare}

\nc{\oeq}[1]{\stackrel{(#1)}{=}}

\nc{\CC}{\mathbb{C}}	\nc{\QQ}{{\mathbb Q}}
\nc{\RR}{{\mathbb R}} \nc{\ZZ}{{\mathbb Z}}

\nc{\cala}{{\mathcal A}} \nc{\calb}{{\mathcal B}}
\nc{\calc}{{\mathcal C}}
\nc{\cald}{{\mathcal D}} \nc{\cale}{{\mathcal E}}
\nc{\calf}{{\mathcal F}} \nc{\calg}{{\mathcal G}}
\nc{\calh}{{\mathcal H}} \nc{\cali}{{\mathcal I}}
\nc{\call}{{\mathcal L}} \nc{\calm}{{\mathcal M}}
\nc{\caln}{{\mathcal N}} \nc{\calo}{{\mathcal O}}
\nc{\calp}{{\mathcal P}} \nc{\calr}{{\mathcal R}}
\nc{\cals}{{\mathcal S}} \nc{\calt}{{\mathcal T}}
\nc{\calu}{{\mathcal U}} \nc{\calw}{{\mathcal W}} \nc{\calk}{{\mathcal K}}
\nc{\calx}{{\mathcal X}} \nc{\CA}{\mathcal{A}}   \nc{\calq}{\mathcal{Q}}

\nc{\fraka}{{\mathfrak a}} \nc{\frakA}{{\mathfrak A}}
\nc{\frakb}{{\mathfrak b}} \nc{\frakB}{{\mathfrak B}}
\nc{\frakD}{{\mathfrak D}} \nc{\frakF}{\mathfrak{F}}
\nc{\frakf}{{\mathfrak f}} \nc{\frakg}{{\mathfrak g}}
\nc{\frakH}{{\mathfrak H}} \nc{\frakL}{{\mathfrak L}}
\nc{\frakM}{{\mathfrak M}} \nc{\bfrakM}{\overline{\frakM}}
\nc{\frakm}{{\mathfrak m}} \nc{\frakP}{{\mathfrak P}}
\nc{\frakN}{{\mathfrak N}} \nc{\frakp}{{\mathfrak p}}
\nc{\frakS}{{\mathfrak S}} \nc{\frakT}{\mathfrak{T}}

\font\cyr=wncyr10 \font\cyrs=wncyr7

\nc{\vsa}{\vspace{-.1cm}} \nc{\vsb}{\vspace{-.2cm}}
\nc{\vsc}{\vspace{-.3cm}} \nc{\vsd}{\vspace{-.4cm}}
\nc{\vse}{\vspace{-.5cm}}

\nc{\li}[1]{\textcolor{red}{#1}}
\nc{\lir}[1]{\textcolor{red}{Li:#1}}
\nc{\zb}[1]{\textcolor{blue}{Task: #1}}

\definecolor{revdarkred}{rgb}{0.56,0.08,0.11}
\definecolor{revblue}{rgb}{0.05,0.20,0.73}
\definecolor{revpurple}{rgb}{0.41,0.08,0.49}
\usepackage{mathtools,booktabs,enumitem}
\usetikzlibrary{arrows.meta}
\setlist[enumerate]{itemsep=3pt,topsep=4pt,leftmargin=*}
\backrefparscantrue
\hypersetup{colorlinks=true,linkcolor=blue,citecolor=blue,urlcolor=blue}
\newcommand{\kk}{\mathbf{k}}
\newcommand{\term}[1]{\textbf{#1}}
\newcommand{\eps}{\varepsilon}
\newcommand{\cR}{\delta_R}
\newcommand{\cL}{\delta_L}
\newcommand{\D}{\mathscr D}
\newcommand{\B}{\mathscr B}
\newcommand{\T}{\mathscr T}
\newcommand{\At}{\mathscr A}
\newcommand{\FH}{\mathsf{Hopf}_{\mathrm{com}}}
\renewcommand{\cir}{\mathbin{\circ}}
\newcommand{\Bi}{\mathsf{Bialg}^{0}_{\mathrm{com}}}
\newcommand{\Dzero}{\mathscr D^{0}}
\newcommand{\Bzero}{\mathscr B^{0}}
\newcommand{\Tzero}{\mathscr T^{0}}
\newcommand{\Azero}{\mathscr A^{0}}
\newcommand{\Pzero}{\mathscr P^{0}}
\RenewDocumentCommand{\mcite}{o m}{%
  \IfNoValueTF{#1}{\cite{#2}}{\cite[#1]{#2}}}
\date{December 29, 2026}

\begin{document}

\title[Induced structures of differential Hopf algebras]
{Induced structures of differential Hopf algebras}

\author{Chengming Bai}
\address{Chern Institute of Mathematics and LPMC, Nankai University, Tianjin, 300071, China}
\email{baicm@nankai.edu.cn}

\author{Li Guo}
\address{Department of Mathematics and Computer Science, Rutgers University, Newark, NJ 07102, United States}
\email{liguo@rutgers.edu}

\author{Hongyu Xiang}
\address{School of Mathematical Sciences, Sichuan Normal University, Chengdu, 610068, China}
\email{mathxhy@aliyun.com}

\author{Bin Zhang}
\address{School of Mathematics, Sichuan University, Chengdu, 610064, China}
\email{zhangbin@scu.edu.cn}

\begin{abstract}
The classical construction of Gelfand is that a derivation on a commutative algebra gives a Novikov product. We lift this construction to a commutative bialgebra equipped with a biderivation. Keeping the original product
and coproduct leads to four induced structures, described respectively by a Novikov product with two
coproducts, its tensor-square compatibility, a finer separation of
the tensor factors, and a transposed-Poisson bracket. We show that, on a commutative Hopf algebra, each of the induced structures recovers the Hopf algebra biderivation. The resulting correspondences in fact  give an equivalence of categories.
\end{abstract}

\subjclass[2020]{
16T05,  
12H05, 
16T30,  
17B63, 
81T15, 
37K05   
}

\keywords{differential algebra, Hopf algebras; Novikov algebra; coderivation; transposed Poisson algebra}

\maketitle

\vspace{-1cm}

\tableofcontents

\section{Introduction}\mlabel{sec:intro}

A derivation on a commutative algebra induces a Novikov algebra and a transposed Poisson algebra. With a biderivation on a commutative Hopf algebra, we determine four induced
structures by keeping the Hopf algebra operations.

\subsection{Motivation}
This study brings together two developments: induced structures of differential algebras and differential Hopf algebras, to put various structures in a general framework.

\subsubsection{Induced structures from differential algebras}
For a commutative associative algebra equipped with a derivation $D$, the classical differential construction, attributed to S.~I.~Gelfand and recorded in the work of I.~M.~Gelfand and I.~Ya.~Dorfman~\mcite{GD,BokutChenZhang2018}, shows that the product
\begin{equation}\mlabel{eq:intro-based}
 a\cir b:=aD(b)
\end{equation}
defines a Novikov algebra~\mcite{BalNov1985,GD}. The connections with Hamiltonian operators originate in the work
of Gelfand and Dorfman~\mcite{GD}; the independently developed
hydrodynamic-type formulation of Balinskii and Novikov is recorded
in~\mcite{BalNov1985}. Further differential
realizations appear in the free-algebra results of
Kolesnikov--Sartayev--Orazgaliev~\mcite{KSO}, the noncommutative
generalization of Kolesnikov--Sartayev~\mcite{KolesnikovSartayev2023},
and the multi-Novikov structures related to regularity structures
and stochastic partial differential equations~\mcite{BrD,GWZ}.

Together with the original product, the product $\cir$ gives a Novikov--Poisson algebra in the sense of
Xu~\mcite{XuNP}, where the induced product also satisfies the identities
\[
 (ab)\cir c=a(b\cir c),\qquad
 a\cir(bc)=(a\cir b)c+b(a\cir c).
\]
These identities, not just the Novikov identities, are essential to
the bialgebraic constructions below.
The stronger mixed Leibniz law is an established differential Novikov--Poisson condition~\mcite{BokutChenZhang2018,BBGW}; it should not be confused with the broader Novikov--Poisson compatibility.
The commutator
\begin{equation}\mlabel{eq:intro-tp}
 [a,b]:=aD(b)-bD(a)
\end{equation}
is a Lie bracket satisfying the transposed-Poisson identity~\mcite{BBGW,TPsurvey}.

\subsubsection{Differential Hopf algebras}
Differential Hopf algebras have a separate history. Araki and Browder
studied graded square-zero differentials compatible with both the
product and the coproduct, particularly in Bockstein spectral
sequences and the cohomology of $H$-spaces
\mcite{Araki1961,Browder1963}. Their differential has a graded Leibniz
rule and a graded coderivation rule; the later
$\lambda$-modified theory~\mcite{ArakiYosimura1971} has a different
compatibility. In differential algebraic geometry, ordinary
Hopf biderivations instead describe multiplicative algebraic vector
fields on affine groups and coordinate Hopf algebras of differential
algebraic groups~\mcite{DGroup2018,Ovchinnikov2008}. The latter include the coordinate differential Hopf algebras of
$GL_n$: their coordinate rings are commutative, while their
coproducts encode the generally noncommutative multiplication of
matrices. Differential quasi-shuffle Hopf algebras also arise in
differential Birkhoff decomposition and the renormalization of
multiple zeta values~\mcite{GuoZhang2008,Hoffman2000}. In
particular, the standard Hopf algebra of quasisymmetric functions
admits nonzero biderivations other than its Euler operator.
Thus commutativity of the source \emph{multiplication}, required for
the ordinary Novikov induction, does not entail cocommutativity
of its coproduct.

\subsection{Induced structures on differential Hopf algebras}
The two developments meet when $D$ is simultaneously a derivation and
a coderivation, a biderivation:
\begin{equation}\mlabel{eq:intro-bider}
 D(ab)=D(a)b+aD(b),\qquad
 \Delta_BD=(D\otimes\id+\id\otimes D)\Delta_B.
\end{equation}
For every coassociative coalgebra with a coderivation $D$,
the two coproducts $(\id\otimes D)\Delta_B$ and
$(D\otimes\id)\Delta_B$ satisfy the defining identities of a
\term{noncocommutative Novikov coalgebra}, dual to the
noncommutative Novikov algebra
\mcite{KolesnikovSartayev2023,ZLYG}.
The induced Novikov product and the two ordered coproducts do not, by themselves, specify their compatibility with the original bialgebra operations. Retaining the original multiplication and coproduct allows us to formulate mixed identities relating these operations and thereby construct the four induced bialgebraic structures studied here.

Let $(B,m,\Delta_B,D)$ be a commutative differential bialgebra, without a required unit or counit.
We obtain the induced operations in four forms.

\smallskip\noindent\textbf{1. Novikov triple.}
The most direct extension retains the Novikov product and the two
ordered parts of the coderivation identity:
\begin{equation}\mlabel{eq:intro-triple}
 a\cir b=aD(b),\quad
 \delta_R:=(\id\otimes D)\Delta_B,\quad
 \delta_L:=(D\otimes\id)\Delta_B,\quad
 \Delta_B(a\cir b)=\Delta_B(a)(\delta_L+\delta_R)(b).
\end{equation}
The pair $(\delta_R,\delta_L)$ is a noncocommutative Novikov
coalgebra (Proposition~\mref{prop:noncoNov-coalgebra}); retaining
both components also records their separate compatibilities with the
original coproduct, even when it is not cocommutative.
The definition and the induction functor are in
Definition~\mref{def:Bzero} and Proposition~\mref{prop:B0-forward};
Theorem~\mref{thm:based-rec} establishes recovery of the inducing biderivation on the Hopf base.

\smallskip\noindent\textbf{2. Tensor-Novikov structure.}
The biderivation $D$ induces the derivation
$\widetilde D:=D\otimes\id+\id\otimes D$ on $B\otimes B$, and the
coderivation identity reads $\Delta_BD=\widetilde D\Delta_B$.
The resulting product $X\diamond_\Sigma Y:=X\widetilde D(Y)$ on $B\otimes B$ is given by
\[
 (a\otimes b)\diamond_\Sigma(c\otimes d)
 :=(a\cir c)\otimes bd+ac\otimes(b\cir d),  \quad a, b, c, d\in B.
\]
Then $\diamond_\Sigma$ is a Novikov product and \begin{equation}\mlabel{eq:intro-tensor}
 \Delta_B(a\cir b)=\Delta_B(a)\diamond_\Sigma\Delta_B(b).
\end{equation}
Definition~\mref{def:Tzero} and Proposition~\mref{prop:T0-forward}
give the unit-free construction, while Proposition~\mref{prop:tensor-rec}
establishes biderivation recovery on a Hopf base.

\smallskip\noindent\textbf{3. Atomic Novikov bialgebra.}
The tensor product in the preceding construction has two distinct
contributions. Separating them records on $B\otimes B$ the operators
$E_L:=D\otimes\id$ and $E_R:=\id\otimes D$, their corresponding
products $X\diamond_iY:=XE_i(Y)$, and the four coproducts
$(E_i\otimes\id_{B\otimes B})\Delta_{B\otimes B}$ and $(\id_{B\otimes B}\otimes E_i)\Delta_{B\otimes B}$.
This distinction makes the two tensor factors and their coalgebraic
contributions individually accessible. The unit-free
signature in Definition~\mref{def:Azero} contains \emph{no additional
choice of a source Novikov product}. Proposition~\mref{prop:A0-forward}
gives induction, and Theorem~\mref{thm:atomic-rec} proves recovery
under tensor-factor splitting and synchronization conditions.

\smallskip\noindent\textbf{4. Transposed-Poisson structure.}
The commutator in~\meqref{eq:intro-tp} extends differential induction
of transposed-Poisson algebras to bialgebras: the coproduct preserves
the canonical tensor bracket
\[
 [a\otimes b,c\otimes d]_{B\otimes B}:=[a,c]\otimes bd+ac\otimes[b,d],\qquad
 \Delta_B[a,b]=[\Delta_B(a),\Delta_B(b)]_{B\otimes B}.
\]
Definition~\mref{def:Pzero} and Proposition~\mref{prop:P0-forward}
give the bialgebraic construction; Theorem~\mref{thm:tp-recognition}
establishes recovery of the inducing biderivation from the transposed-Poisson structure. This is a multiplicative
transposed-Poisson compatibility, not a Drinfeld Lie-bialgebra law.

The four unit-free induction functors are faithful but need not be full. On a commutative Hopf algebra, however, the specified unit
and counit recover one Hopf biderivation from each of the four specified induced Hopf structures. In fact,
\begin{equation}\mlabel{eq:intro-recover}
 \begin{aligned}
 D(b)&=1\cir b=[1,b]=(\eps\otimes\id)\delta_R(b)
       =(\id\otimes\eps)\delta_L(b)\\
     &=(\eps\otimes\id)\bigl(1_{H\otimes H}\diamond_R\Delta_H(b)\bigr).
 \end{aligned}
\end{equation}
Theorem~\mref{thm:cat} assembles these biderivation-recovery results into
strict inverse functors over the category of commutative Hopf
algebras. Thus the structures and their homomorphisms on a fixed
Hopf algebra are determined by its biderivations, without requiring
cocommutativity.

Diagram~\mref{fig:induction-cross}, at the beginning of Section~\mref{sec:correspondences}, displays the four induction--recovery pairs and the direct conversions between the induced structures.

\subsection{Organization and conventions}
Sections~\mref{sec:based}--\mref{sec:tp} treat the four
constructions in the order above. Section~\mref{sec:correspondences}
begins with the induction cross in  Diagram~\mref{fig:induction-cross}, and then compares the unit-free
functors and the direct correspondences between induced Hopf structures.
Section~\mref{sec:applications} gives a finite-type matrix-coordinate example on $GL_2$ and a general differential quasi-shuffle construction, including its quasisymmetric-function specialization.

The multiplicative coproduct compatibilities studied here differ from the bialgebra theories for Novikov and transposed-Poisson structures in~\mcite{HBG,HBG2,LB}. In particular, those references use other compatibility frameworks, including infinitesimal and Lie-bialgebra constructions; we do not identify their definitions with the present ones.
The locality versions of some structures in this paper can be found in~\mcite{GXZ}.

Throughout, $\kk$ is a field of characteristic zero, and all tensor
products and structure maps are over $\kk$. We write $B$ for a
possibly nonunital and noncounital bialgebra, and $H$ for a Hopf
algebra with its specified unit, counit, and antipode.

\section{Novikov triples from differential bialgebras}
\mlabel{sec:based}
For a bialgebra with a biderivation, we first define the algebraic and coalgebraic structures induced by the
biderivation, and combine them into a Novikov
triple. We then prove that the unit and counit recover the original biderivation for a Hopf algebra.

\subsection{Differential bialgebras}
\mlabel{subsec:unitfree-source}
For a vector space $A$, we use the flip
 \[
 \tau:A\otimes A \longrightarrow A\otimes A,
 \qquad \tau(a\otimes b)=b\otimes a, \]
\[\sigma_{23}: A\otimes A\otimes A \otimes A\to A\otimes A\otimes A \otimes A, \qquad
\sigma_{23}(a\otimes b\otimes c\otimes d)
 =a\otimes c\otimes b\otimes d.
\]

Let $(B,m,\Delta_B)$ be a commutative bialgebra. Here and below,
a bialgebra is an associative algebra (not necessarily unital)
equipped with a coassociative coproduct (not necessarily counital)
satisfying
\[
\Delta_B \circ m
= (m\otimes m)\circ \sigma_{23}\circ
(\Delta_B\otimes\Delta_B).
\]
Commutativity refers only to the multiplication $m$.

A \term{biderivation} on $B$ is a linear map $D: B\to B$ such that
\begin{equation}\mlabel{eq:bider}
 Dm=m(D\otimes\id+\id\otimes D),\quad
 \Delta_BD=(D\otimes\id+\id\otimes D)\Delta_B.
\end{equation}
The set of all such maps forms a vector space,
denoted by $\operatorname{BiDer}(B)$.

A \term{bialgebra homomorphism} $h:B\to B'$ is linear and satisfies
\[
 hm=m'(h\otimes h),\qquad
 \Delta_{B'}h=(h\otimes h)\Delta_B.
\]
It is a \term{differential bialgebra homomorphism}
$(B,D)\to(B',D')$ if additionally $hD=D'h$.

Let $H=(H,m,u,\Delta_H,\eps,S)$ be a commutative Hopf algebra, that is, a Hopf algebra with the multiplication commutative.
A \term{Hopf biderivation} is a biderivation for the bialgebra $(H,m,\Delta_H)$, that is, a
linear map $D:H\to H$ satisfying
\meqref{eq:bider}.

\begin{proposition} \mlabel{prop:biderivation-antipode}
A biderivation $D$ on a Hopf algebra $(H,m,u,\Delta_H,\eps,S)$ satisfies
 \[
D(1)=0,\qquad \eps D=0,\qquad DS=SD.
\]
\end{proposition}
\begin{proof}
The derivation rule at $1\cdot1$ gives $D(1)=2D(1)$, hence $D(1)=0$.
Applying $\eps\otimes\eps$ to the coderivation identity and using
$(\eps\otimes\eps)\Delta_H=\eps$ gives $\eps D=2\eps D$,
so $\eps D=0$.

Let $R:=\kk[t]/(t^2)$ and $H_R:=H\otimes_\kk R$.
Extend the Hopf structure maps of $H$ to $H_R$ by $R$-linearity,
using the natural identification
$H_R\otimes_R H_R\cong(H\otimes_\kk H)\otimes_\kk R$;
write $S_R:=S\otimes\id_R$ for its antipode.
Define the $R$-linear map
\[
 \varphi(h\otimes r):=h\otimes r+D(h)\otimes tr
 \qquad h\in H,\ r\in R.
\]
Since $t^2=0$, the inverse of $\varphi$ is $\id-tD$,
where $D$ also denotes its $R$-linear extension. For $a,b\in H$,
\[
 \varphi(ab)=ab+t\bigl(D(a)b+aD(b)\bigr)
   =\varphi(a)\varphi(b),
\]
and the coderivation identity gives
\[
 \Delta_R\varphi(a)
 =\Delta_H(a)+t\,(D\otimes\id+\id\otimes D)\Delta_H(a)
 =(\varphi\otimes_R\varphi)\Delta_R(a).
\]
The identities $D(1)=0$ and $\eps D=0$ show that $\varphi$
preserves the unit and counit. Thus $\varphi$ is a bialgebra
automorphism of $H_R$. Conjugation by a bialgebra automorphism
carries an antipode to an antipode, so uniqueness yields
$\varphi S_R\varphi^{-1}=S_R$.
Equivalently, $\varphi S_R=S_R\varphi$; comparing the coefficients
of $t$ on $h\otimes1$ gives $DS(h)=SD(h)$ for every $h\in H$.
\end{proof}

For a Hopf algebra $H$, write $\operatorname{BiDer}(H)$ for the space of its Hopf biderivations.
For a Hopf algebra $H$ and a biderivation $D$ on it, $(H,D)$ is called a differential Hopf algebra.
A \term{Hopf algebra homomorphism} preserves the multiplication,
unit, coproduct, counit and antipode. Such a homomorphism
$h:H\to H'$ is a \term{differential Hopf algebra homomorphism}
from $(H,D)$ to $(H',D')$ if $hD=D'h$.

\begin{definition}\mlabel{def:source-categories}
Let $\Bi$ and $\FH$ denote the categories of commutative bialgebras
and commutative Hopf algebras, with the respective homomorphisms
defined above. We define two categories $\Dzero$ and $\D$ by
\[
 \begin{aligned}
 \operatorname{Ob}(\Dzero)
   &=\{(B,D)\mid B\in\operatorname{Ob}(\Bi),\ D\in\operatorname{BiDer}(B)\},\\
 \operatorname{Hom}_{\Dzero}((B,D),(B',D'))
   &=\{h\in\operatorname{Hom}_{\Bi}(B,B')\mid hD=D'h\},\\
 \operatorname{Ob}(\D)
   &=\{(H,D)\mid H\in\operatorname{Ob}(\FH),\ D\in\operatorname{BiDer}(H)\},\\
 \operatorname{Hom}_{\D}((H,D),(H',D'))
   &=\{h\in\operatorname{Hom}_{\FH}(H,H')\mid hD=D'h\}.
 \end{aligned}
\]
They are categories with composition of maps. The superscript $0$ means that a unit and counit are not required.
\end{definition}

\subsection{Novikov products and compatible coproducts}
We first recall the algebraic construction and define its coalgebraic
compatibilities.

A bilinear operation $\cir$ on a vector space $A$ is called a \term{(left-)Novikov product} if $(A,\cir)$ satisfies the two identities below. Define its associator by
\[
 (a,b,c)_{\cir}:=(a\cir b)\cir c-a\cir(b\cir c)
\]
The two identities are
\begin{equation}\mlabel{eq:nov}
 (a,b,c)_{\cir}=(b,a,c)_{\cir},\qquad
 (a\cir b)\cir c=(a\cir c)\cir b.
\end{equation}

\begin{definition}
A \term{Leibniz--Novikov--Poisson algebra} (\term{LNP algebra})
is a commutative associative algebra $(A,m)$ equipped with a
Novikov product $\cir$ satisfying
\begin{equation}\mlabel{eq:algmixed}
 (ab)\cir c=a(b\cir c),\qquad
 a\cir(bc)=(a\cir b)c+b(a\cir c).
\end{equation}
Equivalently, for each $c\in A$, the right multiplication
$R_c:a\mapsto a\circ c$ is an $A$-module homomorphism,
and for each $a\in A$, the left multiplication
$L_a:b\mapsto a\circ b$ is a derivation of $(A,m)$.
We also call $\cir$ a compatible Novikov product.
\end{definition}

This notion is just the differential Novikov--Poisson structure studied in~\mcite{BBGW,BokutChenZhang2018}, and is chosen to avoid the confusion with the differential algebra already appearing in this study.

Recall that a Novikov--Poisson algebra $(A,m,\circ)$
consists of a commutative associative algebra $(A,m)$
and a Novikov algebra $(A,\circ)$ satisfying
the mixed identities
\[
(ab)\circ c=a(b\circ c),
\]
\[
(a\circ b)c-a\circ(bc)
=(b\circ a)c-b\circ(ac).
\]
A Leibniz-Novikov-Poisson algebra is a Novikov--Poisson algebra.

\begin{proposition} $($\mcite{BokutChenZhang2018}$)$ \mlabel{prop:Gelfand}
Let $(A,m,D)$ be a commutative differential algebra. Define
$a\cir b:=aD(b)$ for $a,b\in A$. Then $(A,m,\cir)$ is a
Leibniz--Novikov--Poisson algebra.
\end{proposition}

\begin{definition}\mlabel{def:coalgebra-pair}
A \term{coalgebra with compatible coproducts} is a tuple
$(V,\Delta,\cR,\cL)$, where $(V,\Delta)$ is a coassociative
coalgebra and $\cR,\cL:V\to V\otimes V$ are linear maps satisfying
\begin{align}
 (\Delta\otimes\id)\cR&=(\id\otimes\cR)\Delta,
 \mlabel{eq:comix1}\\
 (\id\otimes\Delta)\cR
   &=(\cR\otimes\id)\Delta+(\id\otimes\cR)\Delta,
 \mlabel{eq:comix2}\\
 (\id\otimes\Delta)\cL&=(\cL\otimes\id)\Delta,
 \mlabel{eq:comixL1}\\
 (\Delta\otimes\id)\cL
   &=(\cL\otimes\id)\Delta+(\id\otimes\cL)\Delta.
 \mlabel{eq:comixL2}
\end{align}

Let $\mathcal R(V)$ be the space of maps satisfying
\meqref{eq:comix1}--\meqref{eq:comix2}, and $\mathcal L(V)$ be
those satisfying \meqref{eq:comixL1}--\meqref{eq:comixL2}.
These identities express the compatibility of each coproduct
with $\Delta$.
\end{definition}

\begin{definition}
A \term{coderivation} on a coassociative coalgebra $(V,\Delta)$ is a linear map $D:V\to V$
such that
\[
 \Delta D=(D\otimes\id+\id\otimes D)\Delta.
\]
Let  $\operatorname{Coder}(V)$ be the  space of coderivations on $(V, \Delta)$.
\end{definition}

\begin{proposition}\mlabel{p:coderind}
Let $(V,\Delta)$ be a coassociative coalgebra and let $D$ be a
coderivation, let
\[
 \cR:=(\id\otimes D)\Delta,\qquad
 \cL:=(D\otimes\id)\Delta.
\]
be the operators induced by the coderivation $D$, then
$(V,\Delta,\cR,\cL)$ is a coalgebra with compatible coproducts.
\end{proposition}
\begin{proof}
By definition,
\begin{align*}
 (\Delta\otimes\id)\cR&=(\Delta\otimes\id)(\id\otimes D)\Delta \\ &=(\id\otimes\id\otimes D)(\Delta\otimes \id)\Delta\\
    & =(\id\otimes\id\otimes D)(\id\otimes \Delta )\Delta \\
    &=(\id\otimes\cR)\Delta
     \end{align*}
     \begin{align*}
 (\id\otimes\Delta)\cR
 &= (\id\otimes\Delta) (\id\otimes D)\Delta =(\id \otimes \Delta D)\Delta \\
   &=(\id\otimes D\otimes\id
         +\id\otimes\id\otimes D)(\id \otimes \Delta )\Delta\\
    &=(\id\otimes D\otimes\id)(\Delta \otimes \id  )\Delta+(\id\otimes\id\otimes D)(\id \otimes \Delta )\Delta\\
   &=(\cR\otimes\id)\Delta+(\id\otimes\cR)\Delta,
   \end{align*}
similarly, we have
     \begin{align*}
 (\id\otimes\Delta)\cL
   &=(\cL\otimes\id)\Delta,
 (\Delta\otimes\id)\cL
  =(\cL\otimes\id)\Delta+(\id\otimes\cL)\Delta.
\qedhere
\end{align*}
\end{proof}

Dual to the two-product noncommutative Novikov algebra of
Kolesnikov--Sartayev~\mcite{KolesnikovSartayev2023,ZLYG}, we give
\begin{proposition}\mlabel{prop:noncoNov-coalgebra}
Let $(V,\Delta)$ be a coassociative coalgebra and let
$D:V\to V$ be a coderivation. Set
$\delta_R:=(\id\otimes D)\Delta$,
$\delta_L:=(D\otimes\id)\Delta$ and
$\delta_\Sigma:=\delta_R+\delta_L$. Then the pair
$(\delta_R,\delta_L)$ is a
\term{noncocommutative Novikov coalgebra}:
\begin{align}
 (\delta_L\otimes\id)\delta_R
   &=(\id\otimes\delta_R)\delta_L,
 \mlabel{eq:noncoNov1}\\
 (\delta_R\otimes\id)\delta_\Sigma
   &=(\id\otimes\delta_L)\delta_\Sigma.
 \mlabel{eq:noncoNov2}
\end{align}
\end{proposition}

\begin{proof}
From the definitions of $\delta_L$ and $\delta_R$,
\begin{align*}
 (\delta_L\otimes\id)\delta_R
   &=(D\otimes\id\otimes D)(\Delta\otimes\id)\Delta,\\
 (\id\otimes\delta_R)\delta_L
   &=(D\otimes\id\otimes D)(\id\otimes\Delta)\Delta.
\end{align*}
Coassociativity makes the two expressions equal, proving
\meqref{eq:noncoNov1}.
Since $D$ is a coderivation, $\delta_\Sigma=\Delta D$.
Consequently,
\begin{align*}
 (\delta_R\otimes\id)\delta_\Sigma
  &=(\id\otimes D\otimes\id)(\Delta\otimes\id)\Delta D,\\
 (\id\otimes\delta_L)\delta_\Sigma
  &=(\id\otimes D\otimes\id)(\id\otimes\Delta)\Delta D.
\end{align*}
This proves
\meqref{eq:noncoNov2}.
\end{proof}

\begin{remark}\mlabel{rem:noncoNov-scope}
The abstract compatible-pair axioms of
Definition~\mref{def:coalgebra-pair} do not force
\meqref{eq:noncoNov2}. To see this in finite dimension, let
$A:=\kk[t]/(t^3)$ with derivation $d(t)=t$, and let $V:=A^*$.
If $e_0,e_1,e_2$ is dual to $1,t,t^2$, then
\[
 \Delta(e_n)=\sum_{i+j=n}e_i\otimes e_j,\qquad
 D:=d^*,\quad D(e_n)=n e_n.
\]
Put $\delta_R:=(\id\otimes D)\Delta$ and $\delta_L:=0$.
The two pairs of individual compatibility identities hold,
since $D$ and $0$ are coderivations. But
\[
 (\delta_R\otimes\id)(\delta_R+\delta_L)(e_2)
 =e_0\otimes e_1\otimes e_1\ne0
 =(\id\otimes\delta_L)(\delta_R+\delta_L)(e_2).
\]

Thus the four separate compatibility identities of
Definition~\mref{def:coalgebra-pair} do not imply
\meqref{eq:noncoNov2}. Moreover, give $V$ the zero
multiplication and zero Novikov product. The coalgebra coproduct
is then multiplicative, and the mixed synchronization equation
holds because both sides vanish. Hence this example defines an
object of the unit-free category $\Bzero$. It cannot arise from a
single biderivation: if $\delta_L=(D_0\otimes\id)\Delta=0$,
the counit gives $D_0=(\id\otimes\eps)\delta_L=0$, which would
also force $\delta_R=0$, contrary to the example.
This distinction does not affect recovery of the biderivation on the specified Hopf base
of Theorem~\mref{thm:based-rec}, whose hypotheses identify the
separately recovered operators.
\end{remark}

\subsection{Novikov triples and biderivation recovery}
\mlabel{subsec:based-forward}
We combine a compatible Novikov product and a compatible pair of
coproducts through one identity involving the original coproduct.
\begin{definition}
\mlabel{def:Bzero}
A \term{bialgebra with a Novikov triple} is a tuple
$(B,m,\Delta_B,p,\delta_R,\delta_L)$ with $B\in\Bi$ and
maps $p:B\otimes B\to B$ (written $a\cir b$ on elements) and
$\delta_R,\delta_L:B\to B\otimes B$ satisfying:
\begin{enumerate}[label=\textup{(B$^0$\arabic*)}]
\item $p$ is a compatible Novikov product on $(B,m)$;
\item $(B,\Delta_B,\delta_R,\delta_L)$ is a coalgebra with compatible
coproducts in the sense of Definition~\mref{def:coalgebra-pair};
\item for all $a,b\in B$, the mixed synchronization identity holds:
\begin{equation}\mlabel{eq:B0-sync}
\Delta_B(a\cir b)=\Delta_B(a)(\delta_L+\delta_R)(b), \end{equation}
where the multiplication in $B\otimes B$ is componentwise.
\end{enumerate}
Its \term{Novikov triple} is $(p,\delta_R,\delta_L)$.
Let $\Bzero$ denote the category whose objects are these tuples and
whose homomorphisms are defined by
\[
 \operatorname{Hom}_{\Bzero}((B,p,\delta_R,\delta_L),
 (B',p',\delta'_R,\delta'_L))
 :=\bigg\{h\in\operatorname{Hom}_{\Bi}(B,B')\,\bigg|\,
\begin{array}{ll} &hp=p'(h\otimes h),\\
 &(h\otimes h)\delta_s=\delta'_s h\ (s=R,L)
 \end{array} \bigg\}.
\]
\end{definition}

\begin{proposition}
\mlabel{prop:B0-forward}
There is a faithful functor $F_B^0:\Dzero\to\Bzero$, over $\Bi$,
defined by
\begin{equation}\mlabel{eq:B0-formulas}
a\cir b=aD(b),\qquad
\delta_R=(\id\otimes D)\Delta_B,\qquad
\delta_L=(D\otimes\id)\Delta_B.
\end{equation}
$F_B^0(h)=h$ on morphisms.
\end{proposition}
\begin{proof}
Proposition~\mref{prop:Gelfand} gives the Novikov product and its mixed identities, while Proposition~\mref{p:coderind} gives the
four coproduct compatibilities. Moreover,
\begin{align*}
\Delta_B(a\cir b)&=\Delta_B(aD(b))
  =\Delta_B(a)\Delta_B ( D(b) ) \\
&=\Delta_B(a)(D\otimes\id+\id\otimes D)\Delta_B(b)
  =\Delta_B(a)(\delta_L+\delta_R)(b).
\end{align*}

For a differential bialgebra homomorphism $h:(B,D)\to(B',D')$, we have
\begin{align*}
 h\bigl(a\cir b\bigr)&=h(a)D'h(b)=h(a)\cir' h(b),\\
 (h\otimes h)\delta_R
   &=(\id\otimes D')(h\otimes h)\Delta_B=\delta'_R h,\\
 (h\otimes h)\delta_L
   &=(D'\otimes\id)(h\otimes h)\Delta_B=\delta'_L h.
\end{align*}
Hence $F_B^0(h)=h$ defines a faithful functor.
\end{proof}

The next two lemmas
use only an algebra unit and a coalgebra counit, respectively.
\begin{lemma}\mlabel{lem:alg-rec}
Let $(A,m,1)$ be a fixed unital commutative associative algebra, and
let $\mathcal N(A)$ be the set of bilinear operations on $A$
satisfying \meqref{eq:algmixed}. The assignments
\begin{equation}\mlabel{eq:recD}
\begin{aligned}
\operatorname{Der}(A)&\longrightarrow\mathcal N(A),&
D&\longmapsto\cir_D,\quad a\cir_D b:=aD(b),\\
\mathcal N(A)&\longrightarrow\operatorname{Der}(A),&
\cir&\longmapsto D_A:=1\cir(-),
\end{aligned}
\end{equation}
are inverse bijections. Every operation in $\mathcal N(A)$ satisfies the two Novikov identities. If $f:A\to A'$ is a unit-preserving algebra
homomorphism and $D,D'$ correspond to $\cir,\cir'$, respectively,
then $f$ preserves these products if and only if $fD=D'f$.
\end{lemma}

\begin{proof}
Proposition~\mref{prop:Gelfand} shows that $D\mapsto\cir_D$ has
values in $\mathcal N(A)$. Set
$D_A:=1\cir(-)\in\operatorname{End}_{\kk}(A)$. The unit
substitutions $(a,1,b)$ and $(1,a,b)$ in~\meqref{eq:algmixed} give
\[
 a\cir b=(a1)\cir b=a(1\cir b)=aD_A(b),
 \qquad
 D_A(ab)=(1\cir a)b+a(1\cir b)=D_A(a)b+aD_A(b).
\]
Consequently,
\[
 (a\cir b)\cir c=aD_A(b)D_A(c)=(a\cir c)\cir b,
 \qquad
 (a,b,c)_{\cir}=-abD_A^2(c)=(b,a,c)_{\cir}.
\]
For a unit-preserving algebra homomorphism $f:A\to A'$, preservation of
$\cir$ gives
\[
 fD_A(a)=f(1\cir a)=1'\cir'f(a)=D_A'f(a).
\]

Conversely, $fD_A=D_A'f$ gives
\[
 f(a\cir b)=f(a)fD_A(b)
             =f(a)D_A'f(b)=f(a)\cir'f(b).
\]
Finally, $1\cir_Da=D(a)$ and $a\cir b=aD_A(b)$ show that both
composites preserve the original operations and underlying maps.
\end{proof}

\begin{lemma}\mlabel{lem:co-rec}
Let $(V,\Delta,\eps)$ be a fixed counital coassociative coalgebra.
Let $\mathcal R(V)$ and $\mathcal L(V)$ be the spaces defined in
Definition~\mref{def:coalgebra-pair}. There are inverse bijections
\[
 \begin{aligned}
 \operatorname{Coder}(V)&\longleftrightarrow\mathcal R(V),&
 D&\longmapsto(\id\otimes D)\Delta,&
 \cR&\longmapsto(\eps\otimes\id)\cR,\\
 \operatorname{Coder}(V)&\longleftrightarrow\mathcal L(V),&
 D&\longmapsto(D\otimes\id)\Delta,&
 \cL&\longmapsto(\id\otimes\eps)\cL.
 \end{aligned}
\]
Every coderivation $D$ satisfies $\eps D=0$. In particular, a
compatible pair $(\cR,\cL)$ determines two coderivations $D_R$ and $D_L$.
\end{lemma}
Note that there is no guarantee of the equality of $D_R$ and $D_L$. The three-dimensional
counterexample in Remark~\mref{rem:noncoNov-scope} illustrates this
failure even for a counital coalgebra.

\begin{proof}
Put $D_R=(\eps\otimes\id)\cR$ and
$D_L=(\id\otimes\eps)\cL$. Contracting the middle tensor factor in ~\meqref{eq:comix1}
and~\meqref{eq:comixL1} by $\id\otimes\eps\otimes\id$,
before using the co-Leibniz identities, gives
\[
 \cR=(\id\otimes D_R)\Delta,\qquad
 \cL=(D_L\otimes\id)\Delta.
\]
The contractions $\eps\otimes\id\otimes\id$ in
\meqref{eq:comix2} and $\id\otimes\id\otimes\eps$ in
\meqref{eq:comixL2} give, respectively,
\[
 \begin{aligned}
 \Delta D_R
   &=(D_R\otimes\id)\Delta+\cR
     =(D_R\otimes\id+\id\otimes D_R)\Delta,\\
 \Delta D_L
   &=\cL+(\id\otimes D_L)\Delta
     =(D_L\otimes\id+\id\otimes D_L)\Delta.
 \end{aligned}
\]

For every coderivation $F$, the counit laws and the
coderivation identity yield
$$
 \eps F=(\eps\otimes\eps)\Delta F = (\eps F\otimes\eps+\eps\otimes\eps F)\Delta
 =2\eps F,
$$
so $\eps F=0$.
Conversely, the four induced-operator computations above apply to any
coderivation $F$ and the maps $(\id\otimes F)\Delta$ and
$(F\otimes\id)\Delta$. Their contractions are
\[
 (\eps\otimes\id)(\id\otimes F)\Delta=F,
 \qquad
 (\id\otimes\eps)(F\otimes\id)\Delta=F,
\]
which also prove uniqueness in both reconstructions.
\end{proof}

\begin{definition}\mlabel{def:Based}
A \term{Hopf algebra with a Novikov triple} is
$(H,\cir,\cR,\cL)$, where $H\in\FH$,
\[
 \cir:H\otimes H\to H,\qquad \cR,\cL:H\to H\otimes H,
\]
subject to:
\begin{enumerate}[label=\textup{(B\arabic*)}]
\item $(ab)\cir c=a(b\cir c)$ and
$a\cir(bc)=(a\cir b)c+b(a\cir c)$;
\item $(H,\Delta_H,\cR,\cL)$ is a coalgebra with compatible
coproducts as in Definition~\mref{def:coalgebra-pair};
\item the \term{mixed synchronization equation} holds:
\begin{equation}\mlabel{eq:B2}
\Delta_H(a\cir b)=\Delta_H(a)(\cL+\cR)(b).
\end{equation}
\end{enumerate}
Write $p:H\otimes H\to H$ for the bilinear map defined by
$p(a\otimes b):=a\cir b$. The category $\B$ has these as  objects and
\begin{eqnarray*}
\lefteqn{\operatorname{Hom}_{\B}((H,\cir,\cR,\cL),(H',\cir',\cR',\cL'))}\\
&:=\bigg\{h\in\operatorname{Hom}_{\FH}(H,H')\,\bigg|
\begin{array}{c} h\,p=p'(h\otimes h),\\
 (h\otimes h)\cR=\cR'h,\quad
 (h\otimes h)\cL=\cL'h
\end{array} \bigg \}.
\end{eqnarray*}
\end{definition}

\begin{theorem}\mlabel{thm:based-rec}
There are strict inverse functors $\D\rightleftarrows\B$ over $\FH$.
On objects they are
\begin{equation}\mlabel{eq:based-functors}
D\longmapsto(a\cir b=aD(b),\ \cR=(\id\otimes D)\Delta_H,\
\cL=(D\otimes\id)\Delta_H),
\end{equation}
\[
(\cir,\cR,\cL)\longmapsto
D=1\cir(-)=(\eps\otimes\id)\cR=(\id\otimes\eps)\cL.
\]
Both functors act by $h\mapsto h$ on morphisms.
\end{theorem}

\begin{proof}
Lemmas~\mref{lem:alg-rec} and~\mref{lem:co-rec} give
\[
 \begin{gathered}
 D_A=1\cir(-),\qquad a\cir b=aD_A(b),\\
 D_R=(\eps\otimes\id)\cR,\qquad
 D_L=(\id\otimes\eps)\cL,\\
 \cR=(\id\otimes D_R)\Delta_H,\qquad
 \cL=(D_L\otimes\id)\Delta_H,\qquad
 \eps D_R=\eps D_L=0,
 \end{gathered}
\]
where $D_A$ is a derivation and $D_R,D_L$ are coderivations.
Setting $a=1_H$ in~\meqref{eq:B2} gives
\begin{equation}\mlabel{eq:sync-based}
 \Delta_H D_A=(D_L\otimes\id+\id\otimes D_R)\Delta_H.
\end{equation}
The two counital contractions imply
$$
\begin{aligned}
 D_A&=(\eps\otimes\id)\Delta_H D_A=(\eps D_L\otimes\id)\Delta_H
       +(\eps\otimes D_R)\Delta_H=D_R,\\
 D_A&=(\id\otimes\eps)\Delta_H D_A
    =(D_L\otimes\eps)\Delta_H
       +(\id\otimes\eps D_R)\Delta_H=D_L.
 \end{aligned}
$$
Thus $D_A=D_R=D_L=:D$ is a biderivation and recovers all three
specified operations.

Conversely, a Hopf biderivation $D$ induces the mixed Novikov
identities~\meqref{eq:algmixed} and the four coproduct compatibility identities \meqref{eq:comix1}--\meqref{eq:comixL2} by the derivation and coderivation rules. Its mixed
synchronization law is
\[
 \Delta_H(aD(b))
 =\Delta_H(a)\Delta_H D(b)
 =\Delta_H(a)(\cL+\cR)(b).
\]
The contractions $1\cir_D(-)$, $(\eps\otimes\id)\cR$ and
$(\id\otimes\eps)\cL$ all equal the original $D$.
For a Hopf algebra homomorphism  $h:H\to H'$, the unit formulas give
\[
 h(a\cir b)=h(a)\cir'h(b)\quad a,b\in H
 \quad\Longleftrightarrow\quad hD=D'h.
\]
When $hD=D'h$, the induced coproducts are also preserved:
\[
 \begin{aligned}
 (h\otimes h)\cR
   &=(\id\otimes D')(h\otimes h)\Delta_H
     =(\id\otimes D')\Delta_{H'}h=\cR'h,\\
 (h\otimes h)\cL
   &=(D'\otimes\id)(h\otimes h)\Delta_H
     =(D'\otimes\id)\Delta_{H'}h=\cL'h.
 \end{aligned}
\]
Both constructions therefore recover the original objects and
retain the underlying Hopf algebra homomorphisms after either composite.
\end{proof}

\begin{proposition}\mlabel{prop:higher}
Every object of $\B$ satisfies the two multiplicative identities
\begin{align}
\cR(ab)&=\cR(a)\Delta_H(b)+\Delta_H(a)\cR(b),\mlabel{eq:B1R}\\
\cL(ab)&=\cL(a)\Delta_H(b)+\Delta_H(a)\cL(b),\mlabel{eq:B1L}
\end{align}
and the following mixed identities for the two ordered coproducts
\begin{equation}\mlabel{eq:B3}
\delta_i(a\cir b)=\delta_i(a)(\cR+\cL)(b)
 +\Delta_H(a)\delta_i(1\cir b),\qquad i\in\{R,L\}.
\end{equation}
The antipode satisfies
\begin{equation}\mlabel{eq:antipode}
S(a\cir b)=S(a)\cir S(b),\qquad
(S\otimes S)\cR=\tau\cL S,\qquad
(S\otimes S)\cL=\tau\cR S.
\end{equation}
\end{proposition}

\begin{proof}
Put $E_R=\id\otimes D$, $E_L=D\otimes\id$ on $C=H\otimes H$.
For $i=L,R$,
\[
 \begin{aligned}
 \delta_i(ab)&=E_i\bigl(\Delta_H(a)\Delta_H(b)\bigr)
    =\delta_i(a)\Delta_H(b)+\Delta_H(a)\delta_i(b),\\
 \delta_i(a\cir b)&=\delta_i(a)\Delta_HD(b)+\Delta_H(a)\delta_i(D(b)).
 \end{aligned}
\]
Since $D=1\cir(-)$ and $\Delta_HD=\delta_L+\delta_R$, these are
\meqref{eq:B1R}--\meqref{eq:B3}.
By Proposition~\mref{prop:biderivation-antipode}, every Hopf
biderivation commutes with the antipode: $DS=SD$.
Commutativity of $H$ and the antipode identities yield
\[
 \begin{aligned}
 S(a\cir b)&=S(aD(b))=S(a)D(S(b))=S(a)\cir S(b),\\
 \tau\delta_L S
 &=\tau(D\otimes\id)\tau(S\otimes S)\Delta_H
  =(S\otimes S)\delta_R,\\
\hspace{4cm}  \tau\delta_R S
&=\tau(\id\otimes D)\tau(S\otimes S)\Delta_H
  =(S\otimes S)\delta_L. \hspace{4cm} \qedhere
 \end{aligned}
\]
\end{proof}

\begin{proposition}\mlabel{prop:one-sided}
Let $H$ be a commutative Hopf algebra. Suppose that a bilinear map
$\cir:H\otimes H\to H$ satisfies \meqref{eq:algmixed}, that
$\cR:H\to H\otimes H$ belongs to $\mathcal R(H)$, and that
\begin{equation}\mlabel{eq:one-sided-coherence}
 1\cir a=(\eps\otimes\id)\cR(a)\qquad a\in H.
\end{equation}
Then there is a unique Hopf biderivation $D$ inducing both $\cir$
and $\cR$. It is $D=1\cir(-)$, and the unique completion to a
Novikov triple is $\cL=(D\otimes\id)\Delta_H$.
Conversely, every Hopf biderivation gives such data.
\end{proposition}

\begin{proof}
Lemmas~\mref{lem:alg-rec} and~\mref{lem:co-rec} give
\[
 D_A=1\cir(-)\in\operatorname{Der}(H),\qquad
 D_R=(\eps\otimes\id)\cR\in\operatorname{Coder}(H).
\]
Equation~\meqref{eq:one-sided-coherence} gives $D_A=D_R=:D$, hence
$D\in\operatorname{BiDer}(H)$ and
$\cL=(D\otimes\id)\Delta_H$. Theorem~\mref{thm:based-rec}
shows that these three operations satisfy the Novikov-triple axioms.
The contraction formula determines $D$ uniquely, and hence also
$\cL$. Conversely, the product and coproduct induced by a Hopf
biderivation satisfy the displayed equality by the counit identity.
\end{proof}

\subsection{Examples and the role of cocommutativity}
We verify three examples that will be compared again in
Section~\mref{sec:correspondences}. Keeping the examples together
makes the role of cocommutativity visible across all four
constructions. They also show why replacing a Hopf biderivation by an arbitrary
algebra derivation, or replacing $\delta_L$ by $\tau\delta_R$
without cocommutativity, is not valid.

\begin{example}
\mlabel{ex:polynomial-hopf}
Let $H=\kk[z]$ with
\begin{equation}\mlabel{eq:running-polynomial}
 \Delta_H(z):=z\otimes1+1\otimes z,\quad D(z):=z,\quad
 \eps(z):=0,\quad S(z):=-z.
\end{equation}  Every algebra derivation has
the form $D_f=f(z)\partial_z$.  On the generator, the coderivation
identity is
\[
 \Delta_H(f(z))=f(z)\otimes1+1\otimes f(z).
\]
A primitive polynomial satisfies $f(X+Y)=f(X)+f(Y)$.
Putting $Y=X$ gives $(2^r-2)f_r=0$ for its homogeneous component
$f_r$; in characteristic zero only $r=1$ can survive. Thus the
primitive polynomials are exactly $\kk z$.
Give $H\otimes H$  the $H$-bimodule structure
$a\cdot X\cdot b:=\Delta_H(a)X\Delta_H(b)$.
Both $\Delta_H D_f$ and
$(D_f\otimes\id+\id\otimes D_f)\Delta_H$ are derivations
with respect to this action. Their equality is therefore decided on $z$; hence
\[
 D_f\text{ is a Hopf biderivation}
 \quad\Longleftrightarrow\quad f(z)=cz\quad c\in\kk.
\]
In particular, $z\partial_z$ is a biderivation, whereas $\partial_z$
fails the coderivation identity on $z$:
\[
 \Delta_H\partial_z(z)=1\otimes1,\qquad
 (\partial_z\otimes\id+\id\otimes\partial_z)\Delta_H(z)
 =2(1\otimes1).
\]
For $c=1$, Section~\mref{sec:correspondences} gives representative values illustrating the four induced structures for
$H_{\mathrm{pol}}$.
The bracket is given by~\meqref{eq:poly-tp}.
More generally, for an algebra derivation $D$ of
$H=\kk[z_1,\ldots,z_r]$ with primitive generators,
\[
 D\text{ is a Hopf biderivation}
 \quad\Longleftrightarrow\quad
 D(z_i)\in\operatorname{span}_{\kk}\{z_1,\ldots,z_r\}
 \quad 1\leq i\leq r.
\]
To see the multivariable primitive assertion, write a primitive
polynomial as a sum of homogeneous components and again use
$f(2\mathbf z)=2f(\mathbf z)$. Only degree one survives, and every
linear polynomial is primitive. Thus these polynomial examples are
precisely the linear vector fields.
\end{example}

\begin{example}
\mlabel{ex:affine}
Let
\begin{equation}\mlabel{eq:running-affine}
 H=\kk[t,t^{-1},x],\quad
 \Delta_H(t)=t\otimes t,\quad
\Delta_H(x)=x\otimes1+t\otimes x,
 \quad \eps(t)=1,\quad\eps(x)=0.
\end{equation}
The derivation $D(t):=0$, $D(x):=x$ has $D(t^{-1})=0$.
The coderivation identity holds on $t,t^{-1}$ because both sides
vanish, and on $x$ because both sides equal
$x\otimes1+t\otimes x$. Both sides are derivations relative to
$\Delta_H$, so they agree on the whole algebra.  Multiplication is commutative and the
coproduct is not cocommutative.  Its induced operators satisfy
\[
 \cR(x)=t\otimes x,\qquad \cL(x)=x\otimes1,\qquad
 \Delta_HD(x)=x\otimes1+t\otimes x,
\]
and
\[
 \tau\cR(x)=x\otimes t\ne\cL(x).
\]
Thus $\cR+\tau\cR$ cannot replace $\cR+\cL$ in the coderivation
identity.  The interpretation by multiplicative algebraic vector
fields on affine groups is described in
\mcite[Section~2G, Lemma~2.19]{DGroup2018}.
\end{example}

\begin{example}
\mlabel{ex:shuffle}
Let $V:=\kk u\oplus\kk v$ and $H:=T(V)$, with shuffle
multiplication $\ssha$ and deconcatenation
\[
 \begin{aligned}
\Delta_{\mathrm{dec}}(w)=\sum_{w=w'w''}w'\otimes w'',
\end{aligned} \]
including both end cuts. The empty word is the unit and the
counit is projection onto it. Juxtaposition denotes concatenation;
in particular $u\ssha v=uv+vu$. The length operator $D(w):=|w|w$ is a derivation because every
shuffle of words $a,b$ has length $|a|+|b|$. It is a coderivation
because each cut $w=w'w''$ satisfies $|w|=|w'|+|w''|$; explicitly,
\[
 \Delta_{\mathrm{dec}}D(w)
 =\sum_{w=w'w''}(|w'|+|w''|)w'\otimes w''
 =(D\otimes\id+\id\otimes D)\Delta_{\mathrm{dec}}(w).
\]
For words $a,b$,
\[
 a\cir b=|b|(a\ssha b),\qquad
 \cR(uv)=2\,1\otimes uv+u\otimes v.
\]
Co-right-commutativity would require
$(\cR\otimes\id)\cR=(\id\otimes\tau)(\cR\otimes\id)\cR$.
But $\cR(1)=0$, $\cR(u)=1\otimes u$ and therefore
\[
 (\cR\otimes\id)\cR(uv)=1\otimes u\otimes v
 \ne1\otimes v\otimes u
 =(\id\otimes\tau)(\cR \otimes\id)\cR(uv).
\]
Hence $\cR$ fails co-right-commutativity and is not an
ordinary co-Novikov coproduct. Nevertheless, the \emph{pair}
$(\cR,\cL)$ satisfies the noncocommutative Novikov coalgebra
identities~\meqref{eq:noncoNov1}--\meqref{eq:noncoNov2}
by Proposition~\mref{prop:noncoNov-coalgebra}. Similarly,
\[
(\cL\otimes\id)\cL(uv)
 =u\otimes1\otimes v+2u\otimes v\otimes1
  +4uv\otimes1\otimes1,
\]
which fails the corresponding co-Novikov symmetry after flipping
the last two factors. This example lies beyond the cocommutative case.
The middle cut $u\otimes v$ also proves that the original
deconcatenation coproduct is not cocommutative. For the shuffle
Hopf algebra framework associated with multiple zeta values,
see~\mcite{Hoffman}; no Chen-fraction coproduct or numerical-MZV
descent is asserted by this example.
\end{example}

\begin{remark}
For an associative differential algebra with $a\cir b=aD(b)$,
\[
 (a\cir b)\cir c-(a\cir c)\cir b=a[D(b),D(c)].
\]
Right-commutativity can therefore fail. For example, take the
universal enveloping algebra of the free Lie algebra on $u,v$,
with primitive generators and the Euler Hopf derivation. At
$(a,b,c)=(1,u,v)$ the defect is $uv-vu\ne0$.
The constructions of this paper retain commutative multiplication.
\end{remark}

\section{Tensor-Novikov structures from differential bialgebras}\mlabel{sec:tensor}

This section retains the induced product on the bialgebra and expresses its
coproduct compatibility through a canonical product on the tensor
square. We first show that the sum of the two tensor-factor products
defines a Novikov algebra structure, then recover the biderivation in the Hopf algebra case.

\subsection{The canonical tensor product}
Let $B\in\Bi$, and let $\cir$ be a bilinear product on $B$.
On $B\otimes B$, define
\begin{align}\mlabel{eq:halves}
\begin{split}
 (a\otimes b)\diamond_L(c\otimes d)&=(a\cir c)\otimes bd,\\
 (a\otimes b)\diamond_R(c\otimes d)&=ac\otimes(b\cir d),
\end{split}
\end{align}
and let
$\diamond_\Sigma=\diamond_L+\diamond_R$.

\begin{definition}
\mlabel{def:Tzero}
A \term{bialgebra with a compatible Novikov product} is a tuple
$(B,m,\Delta_B,p)$, where  $B\in\Bi$ and the product
 $p:B\otimes B\to B$ is written $a\cir b$ on elements, such that:
\begin{enumerate}[label=\textup{(T$^0$\arabic*)}]
\item $p$ satisfies \meqref{eq:nov} and \meqref{eq:algmixed};
\item for all $a,b\in B$,
\begin{equation}\mlabel{eq:T0-compat}
 \Delta_B(a\cir b)=\Delta_B(a)\diamond_\Sigma\Delta_B(b).
\end{equation}
\end{enumerate}
Let $\Tzero$ denote the category of these objects. A homomorphism
$h:(B,p)\to(B',p')$ is a bialgebra homomorphism satisfying
$h\,p=p'(h\otimes h)$. Its tensor square preserves both products
in \meqref{eq:halves}.
\end{definition}

\begin{lemma}\mlabel{lem:tensor-Novikov}
\cite[Theorem 4.1]{Xu1996}
Let $(A,m)$ be a commutative associative algebra with a compatible
Novikov product $p$. Define
$\diamond_L,\diamond_R$ on $A\otimes A$
by \meqref{eq:halves}. Then $\diamond_L+\diamond_R$ is a
Novikov product on $A\otimes A$.
\end{lemma}

\begin{proposition}\mlabel{prop:T0-forward}
There is a faithful functor
\begin{equation} \mlabel{eq:funtdt}
 F_T^0:\Dzero\longrightarrow\Tzero,\qquad
\left\{ \begin{array}{l} F_T^0(B,D)=(B,p_D),\quad p_D(a,b):=aD(b),\\
 F_T^0(h)=h. \end{array} \right.
\end{equation}
\end{proposition}

\begin{proof}
Differential induction gives \textup{(T$^0$1)}.
On $C:=B\otimes B$ define
$\widetilde D:=D\otimes\id_B+\id_B\otimes D$.
Each summand is a derivation of the commutative algebra $C$,
so their sum is a derivation. For pure tensors
$X=a\otimes b$ and $Y=c\otimes d$,
\begin{align*}
 X\widetilde D(Y)
 &= (a\otimes b)\bigl(D(c)\otimes d+c\otimes D(d)\bigr)\\
 &= aD(c)\otimes bd+ac\otimes bD(d)\\
 &=X\diamond_LY+X\diamond_RY
  =X\diamond_\Sigma Y.
\end{align*}
Bilinearity gives this identity for all $X,Y\in C$.
Moreover,
\begin{align*}
 \Delta_B(a\cir_D b)
 &=\Delta_B(a)\Delta_BD(b)
=\Delta_B(a)\widetilde D\Delta_B(b)
  =\Delta_B(a)\diamond_\Sigma\Delta_B(b).
\end{align*}
For a differential bialgebra homomorphism $h$,
\[
 h(a\cir_D b)=h(a)D'h(b)=h(a)\cir_{D'} h(b).
\]
Thus the assignment is a functor and is injective on hom-sets.
\end{proof}
The functor need not be full; an explicit common counterexample for
all four induction functors is given in
Proposition~\mref{prop:unitfree-four-functors}.

\subsection{Hopf algebras with a compatible Novikov product}
\begin{definition}\mlabel{def:Tensor}
Let $\T$ denote the category whose objects are tuples
$(H,m,1,\Delta_H,\eps,S,p)$ such that $H$ is a commutative Hopf
algebra and $(H,m,\Delta_H,p)$ is a bialgebra with a compatible
Novikov product. Its homomorphisms are Hopf algebra homomorphisms
$h:H\to H'$ such that $h\,p=p'(h\otimes h)$.
\end{definition}

\begin{proposition}\mlabel{prop:tensor-rec}
The assignments
\[
 D\longmapsto p_D,\quad p_D(a,b) :=aD(b),\qquad
 p\longmapsto D_p : =1\cir(-)
\]
define strict inverse functors $\D\rightleftarrows\T$ over $\FH$.
\end{proposition}

\begin{proof}
By Lemma~\mref{lem:alg-rec}, $D_p$ is a derivation and
$a\cir b=aD_p(b)$. Setting $a=1$ in \meqref{eq:T0-compat} gives
\[
 \Delta_HD_p(b)=1_C\diamond_\Sigma\Delta_H(b)
 =(D_p\otimes\id+\id\otimes D_p)\Delta_H(b).
\]
Conversely, multiplicativity of $\Delta_H$ and the coderivation
rule give~\meqref{eq:T0-compat}, as in Proposition~\mref{prop:T0-forward}. For a Hopf algebra homomorphism $h$,
\[
 h\,p=p'(h\otimes h)\quad\Longleftrightarrow\quad hD_p=D_{p'}h,
\]
using $h(1)=1$ in the forward implication and $a\cir b=aD_p(b)$
in the reverse implication. Both composites fix every object and map.
\end{proof}

 \section{Atomic Novikov bialgebras from differential bialgebras}\mlabel{sec:atomic}
The two tensor-factor products retain the two contributions of the
tensor derivation separately. We first define atomic data
without requiring a unit or counit. On a Hopf base these data already
recover two biderivations of the tensor square. We then impose
tensor-factor splitting and synchronization to recover one
biderivation of the original Hopf algebra.

\subsection{Atomic Novikov bialgebras on tensor squares}
For $B\in\Bi$, give $C=B\otimes B$ its tensor-product bialgebra
structure. Thus
\[
 \Delta_C(a\otimes b)
 =\sum(a_{(1)}\otimes b_{(1)})\otimes(a_{(2)}\otimes b_{(2)}).
\]

\begin{definition}
\mlabel{def:Azero}
An \term{atomic Novikov bialgebra} is a tuple
\[
 (B,m,\Delta_B,\diamond_L,\diamond_R,
                    \{\Gamma_i^s\}_{i,s=L,R}),
\]
where $B\in\Bi$, $C=B\otimes B$ has its tensor-product bialgebra
structure, and
\[
 \diamond_i:C\otimes C\longrightarrow C,\qquad
 \Gamma_i^s:C\longrightarrow C\otimes C\qquad i,s=L,R
\]
satisfy:
\begin{enumerate}[label=\textup{(A$^0$\arabic*)}]
\item Each $\diamond_i$ satisfies \meqref{eq:nov} and
\meqref{eq:algmixed} on the commutative algebra $C$, and
$(C,\diamond_\Sigma)$ is a left-Novikov algebra.
\item For each $i=L,R$, $\Gamma_i^R$ satisfies
\meqref{eq:comix1}--\meqref{eq:comix2}, and $\Gamma_i^L$ satisfies
\meqref{eq:comixL1}--\meqref{eq:comixL2}, with $\Delta$ replaced by
$\Delta_C$.
\item For all $X,Y\in C$ and $i=L,R$,
\begin{equation}\mlabel{eq:A0-compat}
 \Delta_C(X\diamond_iY)
 =\Delta_C(X)(\Gamma_i^L+\Gamma_i^R)(Y).
\end{equation}
\end{enumerate}
Let $\Azero$ denote the category of atomic Novikov bialgebras. Its morphisms are bialgebra homomorphisms $h:B\to B'$ such that, with
$h_C=h\otimes h$,
\[
 \begin{gathered}
 h_C(X\diamond_iY)=h_C(X)\diamond_i'h_C(Y),\\
 (h_C\otimes h_C)\Gamma_i^s=\Gamma_i^{\prime s}h_C
 \qquad i,s\in \{L,R\}.
 \end{gathered}
\]
The index $i$ selects one of the two products on $C$, while $s$ selects the tensor factor of $C\otimes C$ into which the operator acts. No Novikov product on $B$ is part of these atomic data.
\end{definition}

\begin{proposition}\mlabel{prop:A0-forward}
There is a faithful functor $F_A^0:\Dzero\to\Azero$ given by
\[
 \begin{aligned}
 E_L&=D\otimes\id_B,&E_R&=\id_B\otimes D,\\
 X\diamond_iY&=XE_i(Y),&
 \Gamma_i^L&=(E_i\otimes\id_C)\Delta_C,\qquad
 \Gamma_i^R=(\id_C\otimes E_i)\Delta_C.
 \end{aligned}
\]
It sends $h$ to $h$ on $B$ and to $h_C=h\otimes h$ on $C$.
\end{proposition}
\begin{proof}
For $a\cir_D b:=aD(b)$, the two products are \meqref{eq:halves}.
The derivation identity for $E_L$, $E_R$ and their sum gives the
two compatible Novikov products and their Novikov sum, by
Proposition~\mref{prop:Gelfand}, applied on $C$.

The maps $E_L$ and $E_R$ are derivations of $C$.
For example, write $\Delta_B(a)=\sum a_{(1)}\otimes a_{(2)}$
and similarly for $b$. Applying the coderivation identity
for $D$ to the first tensor factor gives
\begin{align*}
 \Delta_C E_L(a\otimes b)
 =\sum{}&(Da_{(1)}\otimes b_{(1)})
          \otimes(a_{(2)}\otimes b_{(2)})
       +(a_{(1)}\otimes b_{(1)})
          \otimes(Da_{(2)}\otimes b_{(2)}).
\end{align*}
Applying it to the second factor instead gives
\begin{align*}
 \Delta_C E_R(a\otimes b)
 =\sum{}&(a_{(1)}\otimes Db_{(1)})
          \otimes(a_{(2)}\otimes b_{(2)})
       +(a_{(1)}\otimes b_{(1)})
          \otimes(a_{(2)}\otimes Db_{(2)}).
\end{align*}
These formulas and Leibniz extend from pure tensors to all of $C$,
and show, for $i=L,R$, that
\[
 E_i(XY)=E_i(X)Y+XE_i(Y),\qquad
 \Delta_CE_i=(E_i\otimes\id_C+\id_C\otimes E_i)\Delta_C.
\]

Applying Proposition~\mref{p:coderind} to each coderivation
$E_i$ of $C$ gives the four coproduct compatibility equations. Moreover,
\[
 \Delta_C(XE_i(Y))
 =\Delta_C(X)\Delta_CE_i(Y)
 =\Delta_C(X)(\Gamma_i^L+\Gamma_i^R)(Y).
\]
If $hD=D'h$, then
$$
\begin{aligned}
 h_CE_i&=E_i'h_C, \quad
 (h_C\otimes h_C)\Delta_C=\Delta_{C'}h_C,\\
 h_C(X\diamond_iY)&=h_C(X)\diamond'_i h_C(Y),\quad
 (h_C\otimes h_C)\Gamma_i^s=\Gamma_i^{\prime s}h_C.
\end{aligned}
$$
Thus the atomic assignment preserves precisely the required operations. Its underlying map is $h$, so the functor is faithful.
\end{proof}

\subsection{Factor-split atomic structures and biderivation recovery}
Let $H\in\FH$ and $C:=H\otimes H$, with its tensor-product
Hopf algebra structure. Suppose that the underlying bialgebra of $H$ carries an atomic Novikov bialgebra structure, that is, an object of $\Azero$ as in Definition~\mref{def:Azero}. For each $i=L,R$, the tuple
$(C,\diamond_i,\Gamma_i^R,\Gamma_i^L)$ is then a Hopf algebra
with a Novikov triple. Theorem~\mref{thm:based-rec}, applied to $C$,
recovers a unique Hopf biderivation
$E_i:=1_C\diamond_i(-)$ such that
\begin{equation}\mlabel{eq:A1}
 X\diamond_iY=XE_i(Y),\qquad
 E_i(XY)=E_i(X)Y+XE_i(Y),
\end{equation}
\begin{equation}\mlabel{eq:A2}
 \begin{gathered}
 \Gamma_i^L=(E_i\otimes\id_C)\Delta_C,\qquad
 \Gamma_i^R=(\id_C\otimes E_i)\Delta_C,\\
 \Delta_CE_i=(E_i\otimes\id_C+\id_C\otimes E_i)\Delta_C.
 \end{gathered}
\end{equation}
These identities follow from Definition~\mref{def:Azero} on a Hopf
base; they are not additional axioms. To recover one inducing biderivation on $H$, we impose the following two requirements.

\begin{definition}\mlabel{def:Atomic}
A \term{factor-split atomic Novikov Hopf structure} is a
tuple
\[
 (H,m,1,\Delta_H,\eps,S,\diamond_L,\diamond_R,
             \{\Gamma_i^s\}_{i,s\in\{L,R\}}),
\]
where $H\in\FH$ and the underlying bialgebra, together with the
two products and four coproducts on $C:=H\otimes H$, is an object
of $\Azero$ (Definition~\mref{def:Azero}). Set
$f:=\Delta_H:H\to C$ and $E_i:=1_C\diamond_i(-)$.
The additional requirements are:
\begin{enumerate}[label=\textup{(S\arabic*)}]
\item \emph{Tensor-factor splitting:}
\begin{equation}\mlabel{eq:A3}
 \begin{array}{ll}
 E_L(H\otimes1)\subseteq H\otimes1,&E_L(1\otimes H)=0,\\
 E_R(H\otimes1)=0,&E_R(1\otimes H)\subseteq1\otimes H;
 \end{array}
\end{equation}
\item \emph{Synchronization:} define the product on $H$ by
\begin{equation}\mlabel{eq:source-atom}
 a\cir_{\rm at}b=(\eps_H\otimes\id_H)
                \bigl(f(a)\diamond_Rf(b)\bigr),
\end{equation}
and require
\begin{equation}\mlabel{eq:A4}
 f(a\cir_{\rm at}b)
 =f(a)\diamond_Lf(b)+f(a)\diamond_Rf(b)
 \qquad a,b\in H.
\end{equation}
\end{enumerate}
Let $\At$ be the category of these objects. A morphism is a Hopf
algebra homomorphism $h:H\to K$ such that $h_C:=h\otimes h$
preserves both products and all four coproducts as in
Definition~\mref{def:Azero}.
\end{definition}

\begin{theorem}\mlabel{thm:atomic-rec}
There are strict inverse functors $\D\rightleftarrows\At$ over $\FH$.
Induction is given by
\begin{equation}\mlabel{eq:D-to-atom}
 E_L=D\otimes\id_H,\qquad E_R=\id_H\otimes D,\qquad
 X\diamond_iY=XE_i(Y),
\end{equation}
\begin{equation}\mlabel{eq:D-to-atom-co}
 \Gamma_i^L=(E_i\otimes\id_C)\Delta_C,\qquad
 \Gamma_i^R=(\id_C\otimes E_i)\Delta_C\quad i=L,R.
\end{equation}
The recovery is given by
\begin{equation}\mlabel{eq:rec-atom}
 D(b)=(\eps_H\otimes\id_H)
               \bigl(1_C\diamond_R\Delta_H(b)\bigr).
\end{equation}
Both composites fix all structure maps and morphisms.
\end{theorem}

\begin{proof}
For each $i=L,R$, the atomic Novikov bialgebra axioms and
Theorem~\mref{thm:based-rec} applied on $C$ give a Hopf biderivation
$E_i$ satisfying \meqref{eq:A1}--\meqref{eq:A2}.
Put $j_L(a):=a\otimes1$ and $j_R(a):=1\otimes a$.
By tensor-factor splitting (S1), there are unique linear maps
$D_L,D_R:H\to H$ such that
\[
 \begin{array}{ll}
 E_Lj_L=j_LD_L,&E_Lj_R=0,\\
 E_Rj_L=0,&E_Rj_R=j_RD_R.
 \end{array}
\]
Since $a\otimes b=j_L(a)j_R(b)$, the derivation identity for
$E_L,E_R$ gives
\[
 E_L(a\otimes b)=D_L(a)\otimes b,\qquad
 E_R(a\otimes b)=a\otimes D_R(b).
\]
The maps $j_L,j_R$ are injective Hopf algebra homomorphisms,
with left inverses $\id\otimes\eps_H$ and $\eps_H\otimes\id$,
respectively, and
$\Delta_Cj_i=(j_i\otimes j_i)\Delta_H$.
Restricting the derivation and coderivation identities for $E_L,E_R$
along the injective $j_i$ gives
\[
 \begin{gathered}
 D_i(ab)=D_i(a)b+aD_i(b),\\
 \Delta_HD_i=(D_i\otimes\id+\id\otimes D_i)\Delta_H,
 \qquad\eps_HD_i=0\quad i=L,R.
 \end{gathered}
\]
For example, the coderivation identity for $D_L$ follows by
cancelling $j_L\otimes j_L$ from
\[
 (j_L\otimes j_L)\Delta_HD_L
 =(E_L\otimes\id_C+\id_C\otimes E_L)\Delta_Cj_L
 =(j_L\otimes j_L)(D_L\otimes\id+\id\otimes D_L)\Delta_H.
\]
The map $\eps_H\otimes\id_H:C\to H$ is an algebra
homomorphism. Since $E_R=\id\otimes D_R$, the source product
\meqref{eq:source-atom} is
\[
 a\cir_{\rm at}b=(\eps_H\otimes\id_H)
     \bigl(\Delta_H(a)(\id\otimes D_R)\Delta_H(b)\bigr)=aD_R(b).
\]
Putting $a=1$ in synchronization (S2), and using
$\Delta_H(1)=1_C$, gives
\begin{equation}\mlabel{eq:syncAB}
 \Delta_HD_R=(D_L\otimes\id+\id\otimes D_R)\Delta_H.
\end{equation}
Applying $\id\otimes\eps_H$ and using $\eps_HD_R=0$
yields
\[
 D_R=D_L+(\id\otimes\eps_HD_R)\Delta_H=D_L.
\]
Thus $D:=D_L=D_R$ is a Hopf biderivation. The factor formulas
and \meqref{eq:A1}--\meqref{eq:A2} recover exactly
\meqref{eq:D-to-atom}--\meqref{eq:D-to-atom-co}.
Conversely, Proposition~\mref{prop:A0-forward} shows that a Hopf
biderivation $D$ gives an atomic Novikov bialgebra. The factor
operators $D\otimes\id$ and $\id\otimes D$ satisfy (S1), and
\[
 \Delta_H(aD(b))
 =\Delta_H(a)(D\otimes\id+\id\otimes D)\Delta_H(b)
\]
proves (S2). Hence induction and recovery are inverse on objects.
If $hD=D'h$, then $h_CE_i=E_i'h_C$, so $h_C$ preserves both
products and all four coproducts. Conversely, preservation of
$\diamond_R$, the unit and the coproduct gives
\[
 \begin{aligned}
 hD(b)
 &=(\eps_K\otimes\id_K)h_C
           \bigl(1_C\diamond_R\Delta_H(b)\bigr)
 =(\eps_K\otimes\id_K)
           \bigl(1_{C'}\diamond_R'\Delta_Kh(b)\bigr)
  =D'h(b).
 \end{aligned}
\]
Thus the functors are inverse on morphisms as well.
\end{proof}

The two additional conditions in Definition~\mref{def:Atomic}
are not consequences of the atomic Novikov bialgebra axioms. Take
$H=\kk[z]$ with $z$ primitive and $D=z\partial_z$. The pair
$E_L=\id\otimes D$, $E_R=0$ induces an atomic Novikov bialgebra,
but fails factor splitting (S1) at $1\otimes z$. The pair
$E_L=D\otimes\id$, $E_R=0$ induces an atomic Novikov bialgebra
satisfying (S1), but fails synchronization (S2) at $(1,z)$:
the recovered source product is zero, while the right-hand side
of \meqref{eq:A4} is $z\otimes1\ne0$.

\begin{proposition}
\mlabel{prop:atomic-cross}
For a factor-split atomic Novikov Hopf structure, $[E_L,E_R]=0$. For every $\lambda,\mu\in\kk$, the product $\lambda\diamond_L+\mu\diamond_R$
defines a left-Novikov algebra structure on $C$,
and the brackets $[X,Y]_i=X\diamond_iY-Y\diamond_iX$ are compatible
Lie brackets. For $i,j,s\in\{L,R\}$,
\begin{align}
 \Gamma_i^s(XY)
 &=\Gamma_i^s(X)\Delta_C(Y)+\Delta_C(X)\Gamma_i^s(Y),
 \mlabel{eq:cross-one}\\
 \Gamma_i^s(X\diamond_jY)
 &=\Gamma_i^s(X)(\Gamma_j^L+\Gamma_j^R)(Y)
      +\Delta_C(X)\Gamma_i^s(E_jY).
 \mlabel{eq:cross-two}
\end{align}
On $H$, put $[a,b]_D=aD(b)-bD(a)$. Then
\begin{equation}\mlabel{eq:lie-shadow}
 \Delta_H([a,b]_D)
 =[\Delta_H(a),\Delta_H(b)]_L+[\Delta_H(a),\Delta_H(b)]_R.
\end{equation}
This is a multiplicative identity, not a Drinfeld Lie-bialgebra axiom.
\end{proposition}

\begin{proof}
By Theorem~\mref{thm:atomic-rec}, $E_L=D\otimes\id$ and $E_R=\id\otimes D$.
They commute. For each $s,t\in\kk$, the derivation $sE_L+tE_R$
induces the product $X\diamond_{s,t}Y:=X(sE_L+tE_R)(Y)$, which
defines a left-Novikov algebra structure on $C$. Its commutator
is the Lie bracket $s[X,Y]_L+t[X,Y]_R$.
Put $F_i^L=E_i\otimes\id_C$ and $F_i^R=\id_C\otimes E_i$.
Since each $F_i^s$ is a derivation,
$$ \Gamma_i^s(XY)
 =F_i^s\bigl(\Delta_C(X)\Delta_C(Y)\bigr)
 =\Gamma_i^s(X)\Delta_C(Y)+\Delta_C(X)\Gamma_i^s(Y).
$$
Apply this identity to $XE_j(Y)$ and use
$\Delta_CE_j=(\Gamma_j^L+\Gamma_j^R)$ to obtain
\meqref{eq:cross-two}. Antisymmetrizing \meqref{eq:T0-compat} gives
\meqref{eq:lie-shadow}.
\end{proof}

\section{Transposed-Poisson structures from differential bialgebras}\mlabel{sec:tp}
We lift the induction from differential commutative algebra to transposed Poisson algebras to the level of bialgebras.

\subsection{Transposed Poisson algebras and bialgebras}
A \term{transposed Poisson algebra} is a commutative associative algebra
$(A,m)$ with a Lie bracket satisfying
\begin{equation}\mlabel{eq:tp-identity}
 2z[a,b]=[za,b]+[a,zb].
\end{equation}

The following algebraic construction and its unital converse are known~\mcite[Propositions~2.2 and~2.4]{BBGW}. We recall them before considering bialgebra compatibility.

\begin{proposition}
Let $A$ be a not necessarily unital commutative algebra.
\begin{enumerate}\mlabel{i:indtp1}
\item Every derivation $D:A\to A$ induces a transposed-Poisson bracket
\[
 [a,b]_D:=aD(b)-bD(a),\qquad a,b\in A.
\]
\item \mlabel{i:indtp2}
If $A$ is unital, a transposed-Poisson bracket $[-,-]$ on $A$ induces a derivation
\[
 D(a):=[1,a],\qquad a\in A.
\]
The given bracket is recovered by $[a,b]=aD(b)-bD(a)$. For unital algebra homomorphisms $h:A\to A'$ between such algebras, preservation of the brackets is equivalent to $hD=D'h$.
\end{enumerate}
\mlabel{p:indtp}
\end{proposition}

For a transposed Poisson algebra $A$, its canonical tensor bracket is
\begin{equation}\mlabel{eq:tp-tensor}
 [a\otimes b,c\otimes d]_C=[a,c]\otimes bd+ac\otimes[b,d],
 \qquad C=A\otimes A.
\end{equation}
With the tensor-product multiplication and this bracket,
$C=A\otimes A$ is a transposed Poisson algebra; no unit is required
\mcite[Theorem~2.9]{BBGW}.

\begin{definition}
\mlabel{def:Pzero}
A \term{transposed Poisson bialgebra} is a tuple
$(B,m,\Delta_B,[-,-])$ with $B\in\Bi$ and a bilinear bracket
$[-,-]:B\otimes B\to B$ such that:
\begin{enumerate}[label=\textup{(P$^0$\arabic*)}]
\item $[-,-]$ is a Lie bracket;
\item for all $a,b,z\in B$,
\begin{equation}\mlabel{eq:P0-TP}
 2z[a,b]=[za,b]+[a,zb];
\end{equation}
\item for all $a,b\in B$,
\begin{equation}\mlabel{eq:P0-compat}
 \Delta_B([a,b])=[\Delta_B(a),\Delta_B(b)]_C.
\end{equation}
\end{enumerate}
The category $\Pzero$ has these objects and bialgebra
homomorphisms $h$ satisfying
$h([a,b])=[h(a),h(b)]'$ for all $a,b$.
\end{definition}

The following proposition extends the cited algebraic construction to the retained multiplicative coproduct.

\begin{proposition}
\mlabel{prop:P0-forward}
Let $(B,m,\Delta_B,D)\in\Dzero$. The bracket
$[a,b]_D:=aD(b)-bD(a)$ makes $(B,m,\Delta_B,[-,-]_D)$
a transposed-Poisson bialgebra. More precisely,
\[
 \Delta_B([a,b]_D)=[\Delta_B(a),\Delta_B(b)]_C
 \qquad a,b\in B,
\]
where $C=B\otimes B$ has the tensor bracket~\meqref{eq:tp-tensor}.
The assignment defines a faithful functor $F_P^0:\Dzero\to\Pzero$
with $F_P^0(h)=h$.
\end{proposition}

\begin{proof}
By Proposition~\mref{p:indtp}, the bracket defines a transposed Poisson algebra structure on the underlying commutative algebra. It remains to check compatibility with the coproduct. Put $C=B\otimes B$ and
\[
 \widetilde D=D\otimes\id+\id\otimes D,\qquad
 [X,Y]_C=X\widetilde D(Y)-Y\widetilde D(X).
\]
The displayed bracket agrees with \meqref{eq:tp-tensor} on pure tensors.
Since $\widetilde D$ is a derivation, Proposition~\mref{p:indtp}
shows that this bracket defines a transposed Poisson algebra structure on $C$.
Multiplicativity and co-Leibniz give
\begin{align*}
 \Delta_B([a,b]_D)
 &=\Delta_B(a)\widetilde D\Delta_B(b)
      -\Delta_B(b)\widetilde D\Delta_B(a)
 =[\Delta_B(a),\Delta_B(b)]_C.
\end{align*}
Finally, $hD=D'h$ implies
$h([a,b]_D)=[h(a),h(b)]_{D'}$ for all $a,b$; the unchanged underlying maps
give faithfulness.
\end{proof}

 \paragraph{Running models.}
For the affine example,
\[
 [t,x]=tx,\qquad
 [\Delta_H(t),\Delta_H(x)]_C
 =tx\otimes t+t^2\otimes tx=\Delta_H(tx).
\]

 For shuffle words $a,b$ and letters $u,v$,
\[
 [a,b]=(|b|-|a|)(a\ssha b),\qquad
 [1,uv]=2uv=D(uv).
\]

 For the polynomial example,
\begin{equation}\mlabel{eq:poly-tp}
 [z^m,z^n]=(n-m)z^{m+n},\qquad
 \Delta_H([z^m,z^n])=[\Delta_Hz^m,\Delta_Hz^n]_C.
\end{equation}
In particular, $[z,z^2]=z^3$ and
$[1,z^n]=nz^n=D(z^n)$.

 \subsection{Transposed-Poisson Hopf structures and biderivation recovery}
We now include the Hopf unit and counit. Evaluation at the unit recovers the operator, and bracket
preservation by the coproduct becomes the coderivation identity.

\begin{definition}
\mlabel{def:TPHopf}
Let $\mathscr P$ denote the category whose objects are tuples
\[
 (H,m,\Delta_H,1,\eps,S,[-,-]),\qquad H\in\FH,
\]
with a bilinear bracket $[-,-]:H\otimes H\to H$ satisfying:
\begin{enumerate}[label=\textup{(P\arabic*)}]
\item $[-,-]$ is a Lie bracket;
\item $[-,-]$ satisfies \meqref{eq:tp-identity};
\item $\Delta_H$ preserves the canonical tensor bracket:
\begin{equation}\mlabel{eq:tp-hopf}
 \Delta_H([a,b])=[\Delta_H(a),\Delta_H(b)]_C.
\end{equation}
\end{enumerate}
Morphisms are Hopf algebra homomorphisms $h$ with
$h([a,b])=[h(a),h(b)]'$ for all $a,b$.
The unit is the unit of $m$; no condition $[1,-]=0$ is imposed.
Condition \textup{(P3)} is multiplicative, not infinitesimal.
\end{definition}

 \begin{theorem}
\mlabel{thm:tp-recognition}
There are strict inverse functors $\D\rightleftarrows\mathscr P$
over $\FH$, given by
\begin{equation}\mlabel{eq:tp-recovery}
 D\longmapsto[a,b]_D=aD(b)-bD(a),\qquad
 [-,-]\longmapsto D(a)=[1,a].
\end{equation}
\end{theorem}

 \begin{proof}
For a Hopf biderivation $D$, Proposition~\mref{prop:P0-forward}
provides the induced transposed-Poisson bracket and its bialgebra
compatibility. Conversely, Proposition~\mref{p:indtp}(b) gives the known unital converse: $D(b):=[1,b]$ is a derivation and $[a,b]=aD(b)-bD(a)$.
Since $\Delta_H(1)=1_C$, setting $a=1$ in \meqref{eq:tp-hopf}
gives
\[
 \Delta_HD(b)=[1_C,\Delta_H(b)]_C
 =(D\otimes\id+\id\otimes D)\Delta_H(b).
\]
Thus $D$ is a biderivation. For a Hopf algebra homomorphism $h$,
Proposition~\mref{p:indtp}(b) gives the morphism criterion for the underlying unital algebras:
\[
 h([a,b])=[h(a),h(b)]'\quad a,b\in H
 \quad\Longleftrightarrow\quad hD=D'h,
\]
since $h$ preserves the unit. The two assignments are therefore strict
inverses on objects and maps.
\end{proof}

\begin{remark}\mlabel{rem:tp-fourth}
For an object of $\mathscr P$,
\[
 D=[1,-],\qquad a\cir b=aD(b),\qquad
 \delta_R=(\id\otimes D)\Delta_H,\quad
 \delta_L=(D\otimes\id)\Delta_H.
\]
Thus the transposed-Poisson Hopf data determine the same
Novikov triple. Theorem~\mref{thm:cat} assembles the four
structures; it asserts no analogous unit-free inverse.
\end{remark}

\begin{lemma}\mlabel{lem:tp-splitting}
For a factor-split atomic Novikov Hopf structure, let $D$ be the Hopf biderivation
recovered in Theorem~\mref{thm:atomic-rec}. Set, on $C=H\otimes H$,
\[
 [X,Y]_i=XE_i(Y)-YE_i(X)\quad i=L,R,\qquad
 \widetilde D=E_L+E_R.
\]
Then
\begin{equation}\mlabel{eq:tp-atomic}
 \begin{aligned}
 [X,Y]_C&=[X,Y]_L+[X,Y]_R,\\
 \Delta_H([a,b]_D)
 &=[\Delta_H(a),\Delta_H(b)]_L
    +[\Delta_H(a),\Delta_H(b)]_R.
 \end{aligned}
\end{equation}
For any $s,t\in\kk$, the Lie bracket
$s[-,-]_L+t[-,-]_R$ is the commutator of the product
$X\diamond_{s,t}Y:=X(sE_L+tE_R)(Y)$. Together with the ordinary
multiplication of $C$, it defines a transposed Poisson algebra.
\end{lemma}

\begin{proof}
The equality $\widetilde D=E_L+E_R$ gives the first formula by
bilinearity. The second is \meqref{eq:lie-shadow}.
Each $E_i$ is a derivation, so $sE_L+tE_R$ is a derivation.
Applying the established algebraic construction of Proposition~\mref{p:indtp}(a) to the derivation
$sE_L+tE_R$ gives the Lie and transposed-Poisson identities
for the displayed linear combination of brackets.
\end{proof}

\begin{example}\mlabel{ex:tp-affine}
In Example~\mref{ex:affine}, $D(t)=0$ and $D(x)=x$. Hence
\[
 [t,x]_D=tx,\qquad
 [\Delta_H(t),\Delta_H(x)]_C
 =tx\otimes t+t^2\otimes tx
 =\Delta_H([t,x]_D).
\]
This is a multiplicative transposed-Poisson structure on the
coordinate algebra of a nonabelian algebraic group. Its group law is
$(t,x)(s,y)=(ts,x+ty)$, showing that the group itself is nonabelian.
\end{example}
\vspace{-.4cm}

\section{Interconnections among the four induced structures}
\mlabel{sec:correspondences}\mlabel{sec:categories}
We assemble the four constructions and their homomorphisms.
For categorical formulas the retained bracket map on a source $B$ or $H$ is denoted by $\ell$, while its values are written $[a,b]$. The
unit-free forward functors are treated first, followed by
the direct Hopf correspondences and the fixed-base classification.

The source and target categories are
\[
  \begin{array}{c|c|c}
 &\text{source}&\text{targets}\\ \hline
\text{unit and counit optional}&\Dzero&
       \Bzero,\Tzero,\Azero,\Pzero\\
\text{induced Hopf structures}&\D&\B,\T,\At,\mathscr P .
\end{array}
\]
The source categories and abstract target categories are defined in
Definitions~\mref{def:source-categories}, \mref{def:Bzero},
\mref{def:Tzero}, \mref{def:Azero}, \mref{def:Pzero},
\mref{def:Based}, \mref{def:Tensor}, \mref{def:Atomic}
and~\mref{def:TPHopf}. The targets are defined without choosing an
inducing operator. The first row admits faithful forward functors. Only the
Novikov-product-to-bracket map of Proposition~\mref{prop:unitfree-direct}
is asserted directly between unit-free targets. The second row
admits strict inverse functors over $\FH$, from which all the
correspondences between the four induced Hopf structures follow by composition.

The following diagram gives an overview of the correspondences among the four induced Hopf structures; each pair of outer arrows consists of inverse
functors. The central arrows $F_i$ and $R_i$ denote induction and recovery, and the outer arrows $U_{ij}$ and $V_{ji}$ denote the
direct conversions of Propositions~\mref{prop:adj-BT}--\mref{prop:adj-AB}.
The upper and lower arms retain the Novikov triple and the
transposed-Poisson bracket; the left and right arms retain the tensor-Novikov product and the factor-split atomic Novikov Hopf structure.

  
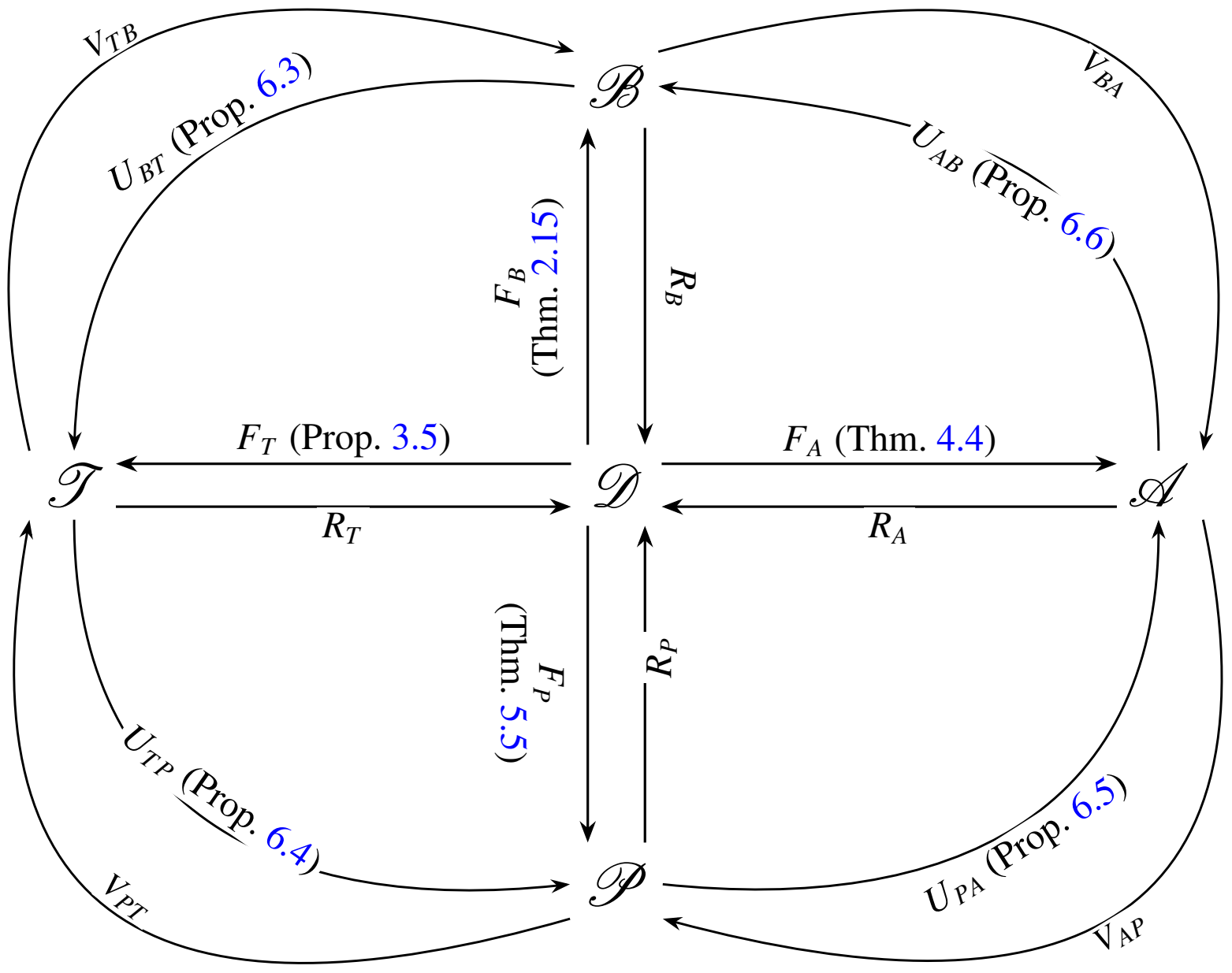
\begin{figure}[H]
\centering
\refstepcounter{figure} \mlabel{fig:induction-cross}

  \begin{tikzpicture}[>=Stealth,
 cat/.style={font=\large,inner sep=3pt},
 arr/.style={-{Stealth[length=1.8mm,width=1.35mm]},line width=0.6pt},
 edgearr/.style={-{Stealth[length=1.6mm,width=1.15mm]},line width=0.55pt},
 ann/.style={font=\scriptsize,inner sep=1.2pt,fill=white},
 edgeann/.style={font=\scriptsize,inner sep=1pt,fill=white},
 outann/.style={font=\tiny,inner sep=0.8pt,fill=white}]
\node[cat] (Bnode) at (0,3.35) {$\B$};
\node[cat] (Pnode) at (0,-3.35) {$\mathscr P$};
\node[cat] (Tnode) at (-4.55,0) {$\T$};
\node[cat] (Anode) at (4.55,0) {$\At$};
\node[cat] (Dnode) at (0,0) {$\D$};
\draw[arr] (-0.24,0.34)--(-0.24,3.00);
\node[ann,rotate=90,align=center] at (-0.73,1.66)
 {$F_B$\\[-2pt](Thm.~\mref{thm:based-rec})};
\draw[arr] (0.24,3.00)--(0.24,0.34);
\node[ann,rotate=-90] at (0.54,1.66) {$R_B$};
\draw[arr] (-0.24,-0.34)--(-0.24,-3.00);
\node[ann,rotate=-90,align=center] at (-0.73,-1.66)
 {$F_P$\\[-2pt](Thm.~\mref{thm:tp-recognition})};
\draw[arr] (0.24,-3.00)--(0.24,-0.34)
 node[midway,right=4pt,ann,rotate=90] {$R_P$};
\draw[arr] (-0.38,0.18)--(-4.20,0.18)
 node[midway,above,ann] {$F_T$ (Prop.~\mref{prop:tensor-rec})};
\draw[arr] (-4.20,-0.18)--(-0.38,-0.18)
 node[midway,below,ann] {$R_T$};
\draw[arr] (0.38,0.18)--(4.20,0.18)
 node[midway,above,ann] {$F_A$ (Thm.~\mref{thm:atomic-rec})};
\draw[arr] (4.20,-0.18)--(0.38,-0.18)
 node[midway,below,ann] {$R_A$};
\draw[edgearr] (Bnode.west) to[out=174,in=88,looseness=1.22]
 node[pos=.49,above,sloped,edgeann] {$U_{BT}$ (Prop.~\mref{prop:adj-BT})} (Tnode.north);
\draw[edgearr] (Tnode.north west) to[out=103,in=165,looseness=1.59]
 node[pos=.51,above,sloped,outann] {$V_{TB}$} (Bnode.north west);
\draw[edgearr] (Tnode.south) to[out=270,in=186,looseness=1.22]
 node[pos=.49,above,sloped,edgeann] {$U_{TP}$ (Prop.~\mref{prop:adj-TP})} (Pnode.west);
\draw[edgearr] (Pnode.south west) to[out=196,in=260,looseness=1.59]
 node[pos=.51,above,sloped,outann] {$V_{PT}$} (Tnode.south west);
\draw[edgearr] (Pnode.east) to[out=354,in=270,looseness=1.22]
 node[pos=.49,below,sloped,edgeann] {$U_{PA}$ (Prop.~\mref{prop:adj-PA})} (Anode.south);
\draw[edgearr] (Anode.south east) to[out=282,in=345,looseness=1.59]
 node[pos=.51,below,sloped,outann] {$V_{AP}$} (Pnode.south east);
\draw[edgearr] (Anode.north) to[out=90,in=354,looseness=1.22]
 node[pos=.49,below,sloped,edgeann] {$U_{AB}$ (Prop.~\mref{prop:adj-AB})} (Bnode.east);
\draw[edgearr] (Bnode.north east) to[out=15,in=80,looseness=1.59]
 node[pos=.51,below,sloped,outann] {$V_{BA}$} (Anode.north east);
\end{tikzpicture}
 \par\smallskip
{\small\textbf{Diagram~\thefigure}. Induction, recovery, and direct
   conversion among the four induced Hopf structures.}
\end{figure}
\subsection{The four forward functors without requiring units or counits}
\paragraph{Induction formulas.}
\mlabel{par:unitfree-induction}
Let $(B,m,\Delta_B,D)\in\Dzero$ and $C=B\otimes B$.
The four families of operations are induced from the same biderivation and correspond to the Novikov triple, tensor-Novikov, atomic Novikov bialgebra, and transposed-Poisson structures.
\noindent\textit{Novikov triple:}
\begin{equation}\mlabel{eq:unitfree-basic}
 a\cir b=aD(b),\qquad
 \delta_R=(\id\otimes D)\Delta_B,\qquad
 \delta_L=(D\otimes\id)\Delta_B.
\end{equation}
\noindent\textit{Tensor-Novikov structure:}
The retained source product is $p_D$ from \meqref{eq:unitfree-basic},
and its tensor-square product is the sum below.
\begin{equation}\mlabel{eq:unitfree-diamonds}
 \begin{aligned}
 (a\otimes b)\diamond_L(c\otimes d)&=(aD(c))\otimes bd,\\
 (a\otimes b)\diamond_R(c\otimes d)&=ac\otimes(bD(d)).
 \end{aligned}
\end{equation}
\noindent\textit{Atomic Novikov bialgebra:}
\begin{equation}\mlabel{eq:unitfree-atoms}
 \begin{gathered}
 E_L=D\otimes\id,\qquad E_R=\id\otimes D,\qquad
 X\diamond_iY=XE_i(Y),\\
 \Gamma_i^s=\begin{cases}
  (E_i\otimes\id_C)\Delta_C,&s=L,\\
  (\id_C\otimes E_i)\Delta_C,&s=R,
 \end{cases}\qquad i=L,R.
 \end{gathered}
\end{equation}
 \noindent\textit{Transposed-Poisson structure:}
\begin{equation}\mlabel{eq:unitfree-lie}
 [a,b]=aD(b)-bD(a).
\end{equation}
 These give a Novikov triple, a tensor product, atomic products with
four induced operators, and a transposed-Poisson bracket. They satisfy
\begin{align}
 \Delta_BD&=\delta_L+\delta_R,
 \mlabel{eq:unitfree-coder}\\
 \Delta_B(a\cir b)
   &=\Delta_B(a)(\delta_L+\delta_R)(b)\nonumber\\
   &=\Delta_B(a)\diamond_L\Delta_B(b)
      +\Delta_B(a)\diamond_R\Delta_B(b),
 \mlabel{eq:unitfree-tensor}\\
 \Delta_B([a,b])
   &=[\Delta_B(a),\Delta_B(b)]_L+
       [\Delta_B(a),\Delta_B(b)]_R.
 \mlabel{eq:unitfree-bracket}
\end{align}
For a unit-free Novikov product $p$, the commutator
$p-p^{\mathrm{op}}$ and the tensor sum $\diamond_\Sigma$
are defined without a unit. Neither, in general, determines $p$;
moreover, $p$ need not determine the four atomic coproducts.
For the first assertion, take $B=\kk e$ with $m=\Delta_B=0$:
$p=0$ and $p(e,e)=e$ define distinct compatible Novikov products
with the same zero commutator and tensor sum. For the atomic issue,
consider $B=\kk g\oplus\kk x$ with zero multiplication,
$\Delta_B(g)=g\otimes g$ and
$\Delta_B(x)=g\otimes x+x\otimes g$. Both $D_0=0$ and
$D_1(g)=0,\ D_1(x)=x$ are biderivations and yield $p=0$,
but the induced atomic coproducts differ: for $D_1$,
$\Gamma_R^R(g\otimes x)=(g\otimes g)\otimes(g\otimes x)\ne0$,
whereas they vanish for $D_0$.
\begin{proposition}
\mlabel{prop:unitfree-four-functors}
The functors
\[
 F_B^0:\Dzero\longrightarrow\Bzero,\quad
 F_T^0:\Dzero\longrightarrow\Tzero,\quad
 F_A^0:\Dzero\longrightarrow\Azero,\quad
 F_P^0:\Dzero\longrightarrow\Pzero
\]
are faithful and commute strictly with the forgetful functors to
$\Bi$. None is generally full.
\end{proposition}

\begin{proof}
Faithfulness follows from
Propositions~\mref{prop:B0-forward}, \mref{prop:T0-forward},
\mref{prop:A0-forward} and~\mref{prop:P0-forward}. For non-fullness, take
\[
 B=\kk e,\qquad e^2=0,\qquad\Delta_B(e)=0,\qquad
 D_0=0,\quad D_1(e)=e.
\]
Both $D_i$ are biderivations, with the same retained operations
\[
 p=\ell=\delta_R=\delta_L=0,\qquad
 \diamond_L=\diamond_R=0,\qquad
 \Gamma_i^s=0\quad i,s=L,R.
\]
Thus $\id_B$ preserves each target structure, whereas
\[
 \id_BD_0=0\ne D_1\id_B.
\qedhere
\]
\end{proof}

\begin{proposition}\mlabel{prop:unitfree-direct}
There is a faithful functor over $\Bi$
\[
 U_{TP}^{0}:\Tzero\longrightarrow\Pzero,
 \qquad (B,m,\Delta_B,p)\longmapsto
 (B,m,\Delta_B,\ell=p-p^{\mathrm{op}}),
\]
which satisfies $U_{TP}^{0}F_T^0=F_P^0$.
\end{proposition}

\begin{proof}
The Novikov commutator $[a,b]=a\cir b-b\cir a$ is a Lie bracket.
The two mixed identities imply
$$
 \begin{aligned}
 [za,b]+[a,zb]-2z[a,b]
 &=b(a\cir z)-a(b\cir z)=0,\\
 a(b\cir z)&=(ab)\cir z=b(a\cir z).
 \end{aligned}
$$
The factor formulas~\meqref{eq:halves} transfer the two based
identities to $\diamond_\Sigma$ on $C=B\otimes B$.
By Lemma~\mref{lem:tensor-Novikov}, $(C,\diamond_\Sigma)$ is a Novikov algebra, and the commutator of its product is the tensor bracket $\ell_C$ in~\meqref{eq:tp-tensor}.

Antisymmetrizing~\meqref{eq:T0-compat} gives
\[
 \begin{aligned}
 \Delta_B[a,b]
 &=\Delta_B(a)\diamond_\Sigma\Delta_B(b)
   -\Delta_B(b)\diamond_\Sigma\Delta_B(a)
 =[\Delta_B(a),\Delta_B(b)]_C.
 \end{aligned}
\]
A morphism preserving $p$ also preserves $\ell$; hence the
assignment defines a faithful functor on the specified morphisms.
Substituting $a\cir_D b:=aD(b)$ yields
$U_{TP}^{0}F_T^0=F_P^0$ on objects and morphisms.
\end{proof}

\subsection{Direct conversions between adjacent induced Hopf structures}
\mlabel{subsec:direct-adjacent}
Throughout this subsection, $H$ is a commutative Hopf algebra.
Write $C_H:=H\otimes H$ and $f_H:=\Delta_H:H\to C_H$.
For a Hopf homomorphism $h:H\to K$, put $C_K:=K\otimes K$,
$f_K:=\Delta_K$ and $h_C:=h\otimes h:C_H\to C_K$.
When the source is fixed, we abbreviate $C_H,f_H$ to $C,f$.

\begin{proposition}
\mlabel{prop:adj-BT}
There are strict inverse functors over $\FH$
\[
 U_{BT}:\B\longrightarrow\T,\qquad
 V_{TB}:\T\longrightarrow\B.
\]
The first retains $p$ and forgets $\delta_R,\delta_L$; the second
retains $p$ and sets
\[
 D_p(b)=1\cir b,\qquad
 \delta_R=(\id\otimes D_p)\Delta_H,\quad
 \delta_L=(D_p\otimes\id)\Delta_H.
\]
Both retain the underlying Hopf algebra homomorphism.
\end{proposition}

 \begin{proof}
Theorem~\mref{thm:based-rec} and Proposition~\mref{prop:tensor-rec}
each give the corresponding recovered product and coderivation; hence
\[
 a\cir b=aD_p(b),\qquad
 \Delta_H(a\cir b)
 =\Delta_H(a)(D_p\otimes\id+\id\otimes D_p)\Delta_H(b).
\]
Thus the tensor identity is exactly the synchronization identity
for the recovered induced operators. In either category,
\[
 h\,p=p'(h\otimes h)
 \quad\Longleftrightarrow\quad hD_p=D_p'h
 \quad\Longrightarrow\quad
 (h\otimes h)\delta_s=\delta_s'h,\quad s=L,R.
\]
Both composites recover $p,\delta_R,\delta_L$ and the original maps.
\end{proof}

 \begin{proposition}
\mlabel{prop:adj-TP}
There are strict inverse functors over $\FH$
\[
 U_{TP}:\T\longrightarrow\mathscr P,\qquad
 V_{PT}:\mathscr P\longrightarrow\T
\]
with object formulas
\[
 U_{TP}:\ [a,b]=a\cir b-b\cir a,\qquad
 V_{PT}:\ a\cir b=a[1,b].
\]
Both retain the underlying Hopf algebra homomorphisms.
\end{proposition}

 \begin{proof}
Proposition~\mref{prop:tensor-rec} and
Theorem~\mref{thm:tp-recognition} recover Hopf biderivations
\[
 D_p=1\cir(-),\qquad D_\ell=[1,-].
\]

 Their reconstructions satisfy
\[
\begin{aligned}
 a\cir b&=aD_p(b),&
 [a,b]&=aD_\ell(b)-bD_\ell(a),\\
 b\cir 1&=0,&
 [1,b]&=1\cir b-b\cir 1=1\cir b.
\end{aligned}
\]

 Hence both composites recover their source operations. For a Hopf algebra homomorphism,
\[
 h\,p=p'(h\otimes h)
 \quad\Longleftrightarrow\quad hD=D'h
 \quad\Longleftrightarrow\quad h\ell=\ell'(h\otimes h).
\qedhere
\]
\end{proof}

 \begin{proposition}
\mlabel{prop:adj-PA}
There are strict inverse functors over $\FH$
\[
 U_{PA}:\mathscr P\longrightarrow\At,\qquad
 V_{AP}:\At\longrightarrow\mathscr P.
\]
Given $\ell$, put $D_\ell=[1,-]$ and
\[
\begin{gathered}
 E_L=D_\ell\otimes\id,\qquad E_R=\id\otimes D_\ell,\\
 X\diamond_iY=XE_i(Y),\qquad
 \Gamma_i^L=(E_i\otimes\id_C)\Delta_C,\quad
 \Gamma_i^R=(\id_C\otimes E_i)\Delta_C.
\end{gathered}
\]

 Conversely, set
\begin{equation}\mlabel{eq:PA-direct}
 [a,b]=(\eps\otimes\id)
 \bigl(f(a)\diamond_R f(b)-f(b)\diamond_R f(a)\bigr).
\end{equation}
The maps on the source and tensor square are $h$ and $h_C$.
\end{proposition}

 \begin{proof}
Theorem~\mref{thm:tp-recognition} makes $D_\ell$ a Hopf
biderivation; Theorem~\mref{thm:atomic-rec} gives the corresponding factor-split atomic Novikov Hopf structure. Conversely, Theorem~\mref{thm:atomic-rec} recovers a unique $D$ with
\[
 E_L=D\otimes\id,\qquad E_R=\id\otimes D,\qquad
 (\eps\otimes\id)(f(a)\diamond_R f(b))=aD(b).
\]
Thus~\meqref{eq:PA-direct} equals $aD(b)-bD(a)$ and
$[1,-]=D$. It recovers both atomic products and all four
induced operators. Preservation of either structure by a Hopf
algebra homomorphism is equivalent to $hD=D'h$.
\end{proof}

 \begin{proposition}
\mlabel{prop:adj-AB}
There are strict inverse functors over $\FH$
\[
 U_{AB}:\At\longrightarrow\B,\qquad
 V_{BA}:\B\longrightarrow\At.
\]
The first is given by
\begin{equation}\mlabel{eq:AB-direct}
\begin{aligned}
 a\cir b&=(\eps\otimes\id)
             \bigl(f(a)\diamond_R f(b)\bigr),\\
 \delta_R(b)&=1_C\diamond_R f(b),\qquad
 \delta_L(b)=1_C\diamond_L f(b).
\end{aligned}
\end{equation}

For the inverse, put $D_p=1\cir(-)$ and form the factor operators
$E_L=D_p\otimes\id$, $E_R=\id\otimes D_p$, their products and their four induced operators by~\meqref{eq:D-to-atom}--\meqref{eq:D-to-atom-co}. Both retain the underlying Hopf algebra homomorphisms.
\end{proposition}

\begin{proof}
Theorem~\mref{thm:atomic-rec} gives
\[
 a\cir b=aD(b),\qquad
 1_C\diamond_R f(b)=(\id\otimes D)\Delta_H(b),\quad
 1_C\diamond_L f(b)=(D\otimes\id)\Delta_H(b).
\]
These define the recovered Novikov triple. Conversely,
Theorem~\mref{thm:based-rec} recovers the same $D$ and hence the
original factor-split atomic operations. Preservation of $p$
recovers $hD=D'h$ by the unit; preservation of $\diamond_R$
recovers it by setting $X=1_C$, $Y=f(b)$ and contracting by
$\eps\otimes\id$. Thus the composites are also identities on hom-sets.
\end{proof}

\begin{remark}
\mlabel{rem:adj-paths}
Every conversion between the four induced Hopf structures retains the underlying Hopf algebra and
the recovered biderivation. Therefore composites of the conversions in Propositions~\mref{prop:adj-BT}--\mref{prop:adj-AB} with the same endpoints define identical functors. In particular,
\[
 \B\longrightarrow\T\longrightarrow\mathscr P,\qquad
 \B\longrightarrow\At\longrightarrow\mathscr P,\qquad
 \B\longrightarrow\D\longrightarrow\mathscr P
\]
all assign
\[
 D=1\cir(-),\qquad
 [a,b]=aD(b)-bD(a)=a\cir b-b\cir a.
\]
\end{remark}

\subsection{The categorical correspondence and its formulas}
We now consider the differential Hopf category $\D$ and the four categories
$\B,\T,\At,\mathscr P$ of specified induced Hopf structures. Their base $H$ has unit, counit and
antipode; $\Delta_H$ need not be cocommutative. Reconstruction from $p$ or $\ell$ already holds for the
corresponding unital bialgebras with multiplicative, unit-preserving
coproducts; it does not require their antipodes. The strict inverse functors below concern the four specified Hopf structures and do not extend to the unit-free categories.

\begin{theorem}\mlabel{thm:cat}
The categories $\B,\T,\At,\mathscr P$ are each isomorphic to
$\D$ over $\FH$ by the induction and recovery functors of
Theorems~\mref{thm:based-rec}, \mref{thm:atomic-rec},
\mref{thm:tp-recognition} and Proposition~\mref{prop:tensor-rec}.
If $F_i$ and $R_i$ denote these inverse functors, the conversion
from induced structure $i$ to induced structure $j$ is $F_jR_i$.
All composites of the indicated conversions with the same endpoints coincide, and retain the underlying Hopf algebra homomorphisms.
\end{theorem}

\begin{proof}
Let $F_i:\D\to\mathscr C_i$ and $R_i:\mathscr C_i\to\D$ be the
pairs in Theorem~\mref{thm:based-rec},
Proposition~\mref{prop:tensor-rec}, Theorem~\mref{thm:atomic-rec}
and Theorem~\mref{thm:tp-recognition}, where
$\mathscr C_i=\B,\T,\At,\mathscr P$. Their recovery formulas give
\[
 R_iF_i=\id_\D,\qquad F_iR_i=\id_{\mathscr C_i}.
\]
Each adjacent conversion equals $F_jR_i$, by
Propositions~\mref{prop:adj-BT}--\mref{prop:adj-AB}. Hence
\[
 (F_kR_j)(F_jR_i)=F_kR_i.
\]

The dictionaries follow by substitution. In particular,
\[
\begin{aligned}
 1_C\diamond_R f(b)&=(\id\otimes D)\Delta_H(b),\\
 1_C\diamond_L f(b)&=(D\otimes\id)\Delta_H(b),\\
 (\eps\otimes\id)(f(a)\diamond_R f(b))
   &=aD(b)
   =(\id\otimes\eps)(f(a)\diamond_L f(b)).
\end{aligned}
\]
Preservation of $p$ or $\ell$ recovers $hD=D'h$ by evaluation
at $1$. Preservation of $\diamond_R$ gives
\[
\begin{aligned}
 hD(b)
 &=(\eps_K\otimes\id)\,
       h_C(1_C\diamond_R f_H(b))\\
 &=(\eps_K\otimes\id)
       (1_{C_K}\diamond_R'f_K(h(b)))=D'h(b),
\end{aligned}
\]
where $f_H=\Delta_H$, $f_K=\Delta_K$ and $C_K=K\otimes K$.

Conversely, $hD=D'h$ preserves every reconstruction formula.
Thus every composite of the indicated conversions from induced structure
$i$ to induced structure $j$ equals $F_jR_i$ on objects and morphisms;
in particular, every closed conversion path is the identity functor.
\end{proof}

Diagram~\mref{fig:induction-cross}, placed at the beginning of
this section, summarizes these correspondences. The following tables record the biderivation-recovery formulas and direct conversions. The direct conversions listed below have strict inverses by Theorem~\mref{thm:cat}.

The recovery dictionary is:
\begin{center}\small
\renewcommand{\arraystretch}{1.3}
\begin{tabular}{@{}p{0.14\linewidth}p{0.36\linewidth}p{0.42\linewidth}@{}}
\toprule
Induced structure & Retained data beyond $H$ & Recovered Hopf biderivation\\
\midrule
$\B$ (triple) & $p,\delta_R,\delta_L$ &
 $D(b)=1\cir b=(\eps\otimes\id)\delta_R(b)
 =(\id\otimes\eps)\delta_L(b)$\\
$\T$ (tensor) & $p$; the target $\diamond_\Sigma$ is determined by $p$ &
 $D(b)=1\cir b$\\
$\At$ (atomic) & $\diamond_L,\diamond_R$ and
 $\Gamma_i^s$ on $C=H\otimes H$ &
 $D(b)=(\eps\otimes\id)
    (1_C\diamond_R\Delta_H(b))$\\
$\mathscr P$ (TP) & the transposed-Poisson bracket $[-,-]$ &
 $D(b)=[1,b]$\\
\bottomrule
\end{tabular}
\end{center}
\smallskip
Every row determines every operation by
\begin{align}
 a\cir b&=aD(b),& [a,b]&=aD(b)-bD(a),
 \mlabel{eq:cat-rebuild-source}\\
 \delta_R&=(\id\otimes D)\Delta_H,&
 \delta_L&=(D\otimes\id)\Delta_H,
 \mlabel{eq:cat-rebuild-co}\\
 E_L&=D\otimes\id,& E_R&=\id\otimes D,
 \mlabel{eq:cat-rebuild-E}\\
 X\diamond_iY&=XE_i(Y),&
 \Gamma_i^L&=(E_i\otimes\id_C)\Delta_C,\quad
 \Gamma_i^R=(\id_C\otimes E_i)\Delta_C.
 \mlabel{eq:cat-rebuild-atomic}
\end{align}
Here $X,Y\in C$ and $i=L,R$. In particular,
\[
 \diamond_\Sigma=\diamond_L+\diamond_R,\qquad
 [X,Y]_C=X(E_L+E_R)(Y)-Y(E_L+E_R)(X).
\]

Here is a table of direct conversions.
\begin{center}\small
\renewcommand{\arraystretch}{1.27}
\begin{tabular}{@{}p{0.17\linewidth}p{0.74\linewidth}@{}}
\toprule
Passage & Explicit rule\\\midrule
$\B\to\T$ & Forget $\delta_R,\delta_L$; retain $p$ and form
 $\diamond_\Sigma$ from $p$ by~\meqref{eq:halves}.\\
$\T\to\B$ & Set $D=1\cir(-)$ and recover $\delta_R,\delta_L$
 from~\meqref{eq:cat-rebuild-co}.\\
$\B\to\mathscr P$ and $\T\to\mathscr P$ & Take the commutator
 $[a,b]=a\cir b-b\cir a$.\\
$\mathscr P\to\B$ and $\mathscr P\to\T$ & Put $D(b)=[1,b]$,
 then $a\cir b=aD(b)$ and, for $\B$, recover both induced operators.\\
$\T\to\At$ & Recover $D=1\cir(-)$; split
 $\widetilde D=E_L+E_R$ and form all four $\Gamma_i^s$.\\
$\At\to\T$ & Contract either atomic product to recover $p$:
 $a\cir b=(\eps\otimes\id)
 (\Delta_H(a)\diamond_R\Delta_H(b))$
 $=(\id\otimes\eps)
 (\Delta_H(a)\diamond_L\Delta_H(b))$.\\
$\At\to\B$ & Besides $p$, recover
 $\delta_R(b)=1_C\diamond_R\Delta_H(b)$ and
 $\delta_L(b)=1_C\diamond_L\Delta_H(b)$.\\
$\B\to\At$ & Set $D(b)=1\cir b$ and use
 \meqref{eq:cat-rebuild-E}--\meqref{eq:cat-rebuild-atomic}
to obtain both products and the four atomic coproducts.\\
$\At\to\mathscr P$ & Take the commutator of the recovered $p$;
 conversely $\mathscr P\to\At$ uses $D=[1,-]$ in
 \meqref{eq:cat-rebuild-E}--\meqref{eq:cat-rebuild-atomic}.\\
\bottomrule
\end{tabular}
\end{center}

We next consider the morphisms. For corresponding induced Hopf structures on $H$ and $K$
associated with $D$ and $D'$, respectively, let
$h:H\to K$ be an ordinary Hopf algebra homomorphism,
$h_C:=h\otimes h$. The following conditions are equivalent:
\[
\begin{aligned}
 hD&=D'h,\\
 h(a\cir b)&=h(a)\cir' h(b),\\
 h([a,b])&=[h(a),h(b)]',\\
 h_C(X\diamond_RY)&=h_C(X)\diamond_R'h_C(Y).
\end{aligned}
\]
Any one implies preservation of both atomic products and all induced
operators. All conversion functors retain $h$ and $h_C$; their
inverse composites are identity functors on objects and morphisms,
strictly over $\FH$.

These are reconstruction results on the same underlying Hopf algebra.
They do not assert that the displayed compatibilities generate all
identities involving both the algebra product and the coproduct,
with arbitrary numbers of inputs and outputs.

\begin{proposition}
\mlabel{prop:fiberwise-four}
For a fixed commutative Hopf algebra $H$, let
$\operatorname{BiDer}(H)$ be its Hopf biderivations and let
$\mathcal B(H),\mathcal T(H),\mathcal A(H),\mathcal P(H)$ be
the sets of structures on that same $H$ satisfying
Definitions~\mref{def:Based}, \mref{def:Tensor}, \mref{def:Atomic}
and~\mref{def:TPHopf}, respectively. Thus the underlying Hopf
algebra is fixed; only the additional operations vary. Induction gives
canonical bijections
\[
 \operatorname{BiDer}(H)\xrightarrow{\sim}\mathcal B(H),\quad
 \operatorname{BiDer}(H)\xrightarrow{\sim}\mathcal T(H),\quad
 \operatorname{BiDer}(H)\xrightarrow{\sim}\mathcal A(H),\quad
 \operatorname{BiDer}(H)\xrightarrow{\sim}\mathcal P(H).
\]
They commute with transport along Hopf isomorphisms. For any
Hopf algebra homomorphism $h:H\to K$, preservation of corresponding structures is
equivalent to $hD_H=D_Kh$. Thus their hom-sets are the same subset
of $\operatorname{Hom}_{\FH}(H,K)$.
\end{proposition}

\begin{proof}
Theorem~\mref{thm:cat} supplies the inverse bijections and the
morphism criterion. For a Hopf isomorphism $u:H\to K$, transport gives
\[
 D_K=uD_Hu^{-1},\qquad
 p_K=u\,p_H(u^{-1}\otimes u^{-1}),\qquad
 \ell_K=u\,\ell_H(u^{-1}\otimes u^{-1}).
\]
Writing $v:=u\otimes u$, the remaining operations are transported by
\[
\begin{aligned}
 \delta_{s,K}&=v\delta_{s,H}u^{-1},\qquad
 \diamond_{i,K}=v\diamond_{i,H}(v^{-1}\otimes v^{-1}),\qquad
 \Gamma_{i,K}^s=(v\otimes v)\Gamma_{i,H}^s v^{-1}.
\end{aligned}
\]
Substitution in the reconstruction dictionary proves equivariance.
\end{proof}

\paragraph{\it The three running examples.}
\mlabel{par:running-cross}
For $H_{\mathrm{pol}}$ from Example~\mref{ex:polynomial-hopf},
recall~\meqref{eq:running-polynomial}. We have
\[
\begin{gathered}
 z^m\cir z^n=nz^{m+n},\qquad
 [z^m,z^n]=(n-m)z^{m+n},\\
 \delta_L(z^n)+\delta_R(z^n)=n\Delta_H(z^n),\\
 \Delta_H(z^m)\diamond_\Sigma\Delta_H(z^n)
     =n\Delta_H(z^{m+n}),\\
 E_L(z^i\otimes z^j)=i(z^i\otimes z^j),\qquad
 E_R(z^i\otimes z^j)=j(z^i\otimes z^j),\\
 1\cir z^n=[1,z^n]
 =(\eps\otimes\id)(1_C\diamond_R\Delta_H(z^n))=nz^n.
\end{gathered}
\]
This example is cocommutative.

 For the noncocommutative affine Hopf algebra of
Example~\mref{ex:affine}, recalled in~\meqref{eq:running-affine},
the fixed pair $(t,x)$ gives
\[
\begin{gathered}
 t\cir x=tx,\qquad \delta_R(x)=t\otimes x,\qquad
 \delta_L(x)=x\otimes1,\qquad[t,x]=tx,\\
 \Delta_H(t)\diamond_L\Delta_H(x)=tx\otimes t,\qquad
 \Delta_H(t)\diamond_R\Delta_H(x)=t^2\otimes tx,\\
 tx\otimes t+t^2\otimes tx=\Delta_H(tx),\\
 1\cir x=[1,x]
 =(\eps\otimes\id)(1_C\diamond_R\Delta_H(x))=x.
\end{gathered}
\]

 For shuffle--deconcatenation from Example~\mref{ex:shuffle},
the fixed pair $(1,uv)$ gives
\[
\begin{gathered}
 1\cir uv=[1,uv]=2uv,\\
 \delta_R(uv)=2\,1\otimes uv+u\otimes v,\qquad
 \delta_L(uv)=u\otimes v+2uv\otimes1,\\
 1_C\diamond_R\Delta_H(uv)=\delta_R(uv),\qquad
 1_C\diamond_L\Delta_H(uv)=\delta_L(uv),\\
 \delta_L(uv)+\delta_R(uv)=\Delta_H(2uv),\qquad
 (\eps\otimes\id)(1_C\diamond_R\Delta_H(uv))=2uv.
\end{gathered}
\]
The last two examples verify the same recovery formulas with
noncocommutative coproducts.

\section{Natural noncocommutative differential Hopf algebras and applications}\mlabel{sec:applications}

To provide examples of noncocommutative differential Hopf algebras from $GL_2$ and quasi-shuffle Hopf algebras.  Thus the general results developed in this paper apply.

\subsection{A matrix-coordinate example}\mlabel{subsec:matrix-groups}
\noindent
Let
\[
 H:=\kk[x_{11},x_{12},x_{21},x_{22},\det(X)^{-1}],
 \qquad X=(x_{ij})_{1\le i,j\le2},
\]
be the ordinary coordinate Hopf algebra of $GL_2$, with
$\Delta(X)=X_1X_2$, $\eps(X)=I_2$, and $S(X)=X^{-1}$.
Put $A:=\operatorname{diag}(1,0)$ and define the derivation
$D(X):=AX-XA$. Thus
\[
 D(x_{11})=D(x_{22})=0,\qquad
 D(x_{12})=x_{12},\qquad D(x_{21})=-x_{21}.
\]
Since $D(\det X)=0$, this defines a derivation of $H$.
The coderivation identity follows directly from
\[
\begin{aligned}
 (D\otimes\id+\id\otimes D)\Delta(X)
 &=(AX_1-X_1A)X_2+X_1(AX_2-X_2A)\\
 &=A(X_1X_2)-(X_1X_2)A=\Delta D(X).
\end{aligned}
\]
Both sides are derivations relative to $\Delta$, so their equality
on the matrix coordinates extends to $H$, including $\det(X)^{-1}$.
Hence $(H,D)$ is a commutative differential Hopf algebra.
Its coproduct is not cocommutative, since
\[
\begin{aligned}
 (\Delta-\tau\Delta)(x_{12})
 &=x_{11}\otimes x_{12}+x_{12}\otimes x_{22}
 \quad-x_{12}\otimes x_{11}-x_{22}\otimes x_{12}\ne0.
\end{aligned}
\]
The two ordered coproducts induced by $D$ already differ on $x_{12}$:
\[
 \delta_R(x_{12})=x_{11}\otimes x_{12},\qquad
 \delta_L(x_{12})=x_{12}\otimes x_{22}.
\]
They satisfy $\delta_R+\delta_L=\Delta D$, and all four induction
structures of this paper apply to $(H,D)$.

\subsection{Quasi-shuffle Hopf algebras and quasisymmetric functions}
\mlabel{subsec:qsh}
The underlying connected filtered quasi-shuffle Hopf algebra and
its letterwise differential are treated in
Guo--Zhang~\mcite[Theorems~3.4--3.5]{GuoZhang2008}.
We recall the derivation and coderivation verification to fix
conventions for our induced structures.

For a commutative associative differential algebra $(A,d)$,
let $\operatorname{QSh}(A):=\bigoplus_{r\ge0}A^{\otimes r}$, where
$A^{\otimes0}:=\kk1$. On words use the quasi-shuffle
product $*$ determined recursively by
\begin{equation}\mlabel{eq:qsh-recursion}
 (a\otimes u)*(b\otimes v)
 :=a\otimes\bigl(u*(b\otimes v)\bigr)
  +b\otimes\bigl((a\otimes u)*v\bigr)
  +(ab)\otimes(u*v),
\end{equation}
with $1*w=w*1=w$. With the
\emph{deconcatenation} coproduct, we obtain a commutative,
associative bialgebra~\mcite{GuoZhang2008,Hoffman2000}.
For $F_n:=\bigoplus_{0\le r\le n}A^{\otimes r}$,
$F_i*F_j\subseteq F_{i+j}$ and
$\Delta_{\rm dec}F_n\subseteq\sum_{i+j\le n}F_i\otimes F_j$.
Since $F_0=\kk1$, connectedness yields an antipode.
The counit is projection onto the empty word.

\begin{proposition}\mlabel{prop:qsh-diff}
The letterwise extension
\begin{equation}\mlabel{eq:qsh-letter}
 \mathscr D(a_1\otimes\cdots\otimes a_r)
 :=\sum_{j=1}^r a_1\otimes\cdots\otimes d(a_j)
                   \otimes\cdots\otimes a_r,\qquad
 \mathscr D(1):=0,
\end{equation}
is a Hopf biderivation of $\operatorname{QSh}(A)$.
\end{proposition}

\begin{proof}
This is Guo--Zhang~\mcite[Theorem~3.5]{GuoZhang2008}, applied to the commutative differential letter algebra $(A,d)$ with the quasi-shuffle product and deconcatenation coproduct.
\end{proof}

Deconcatenation is cocommutative exactly when $\dim_\kk A\le1$.
Indeed, if $A$ has linearly independent elements $a,b$, then
 \[
 (\Delta_{\rm dec}-\tau\Delta_{\rm dec})(a\otimes b)
 =a\otimes b-b\otimes a\ne0.
\]
Thus $\dim_{\kk}A\ge2$ suffices for the
noncocommutativity.

\begin{example}\mlabel{ex:QSymD2}
Let $A$ have basis $e_a$ for integers $a\ge1$, with
$e_ae_b:=e_{a+b}$. For each integer $q\ge1$, put
$d_q(e_a):=a e_{a+q-1}$. The identity
\[
 d_q(e_ae_b)=(a+b)e_{a+b+q-1}
 =d_q(e_a)e_b+e_ad_q(e_b)
\]
shows that $d_q$ is a derivation. The letter algebra $A$
is fixed as $q$ varies. The corresponding quasi-shuffle
algebra is the usual commutative Hopf algebra
$\operatorname{QSym}$ of quasisymmetric functions; a word
$e_{a_1}\otimes\cdots\otimes e_{a_r}$ corresponds to
$M_{(a_1,\ldots,a_r)}$ in the monomial basis
\mcite{Hoffman2000}. Proposition~\mref{prop:qsh-diff} gives
Hopf biderivations
\[
 D_q(M_{(a_1,\ldots,a_r)})
 :=\sum_{j=1}^r a_j
    M_{(a_1,\ldots,a_j+q-1,\ldots,a_r)}.
\]

For $q=1$ this is the grading derivation, while $q=2$
is non-Euler. For example, with $w:=M_{(1,2)}$,
\begin{align*}
 D_2(w)&=M_{(2,2)}+2M_{(1,3)},\\
 \Delta_{\rm dec}(w)
   &=1\otimes w+M_{(1)}\otimes M_{(2)}+w\otimes1,\\
 \delta_R(w)
   &=1\otimes D_2(w)+2M_{(1)}\otimes M_{(3)},\\
 \delta_L(w)
   &=D_2(w)\otimes1+M_{(2)}\otimes M_{(2)}.
\end{align*}
In particular,
\[
 \delta_L(w)-\tau\delta_R(w)
  =M_{(2)}\otimes M_{(2)}-2M_{(3)}\otimes M_{(1)}\ne0.
\]
For comparison, the underlying deconcatenation coproduct satisfies
\[
 (\Delta_{\rm dec}-\tau\Delta_{\rm dec})(w)
 =M_{(1)}\otimes M_{(2)}-M_{(2)}\otimes M_{(1)}\ne0.
\]
This shows the noncocommutativity of the underlying coproduct.
\end{example}

\noindent{\bf Author contributions. } The authors made equal contributions to the paper.

\noindent{\bf Acknowledgements.}
This work is supported by NSFC (12271265, 12401031, W2412041, 12671037, 12471062, 12621005, W2612040, 12690015), the China Postdoctoral Science Foundation (2024T005TJ,
2024M761507), the Postdoctoral Fellowship Program of CPSF (GZC20240755), Central Government-Guided Fund Project for Local Science and Technology Development in Tianjin (25ZYZYJC00010),  the Fundamental Research Funds for the Central Universities and Nankai Zhide Foundation.

\noindent{\bf Declaration of interests.}
The authors have no conflicts of interest to disclose.

\noindent{\bf Data availability.}
Data sharing is not applicable as no data were created or analyzed.

\noindent{\bf AI Declaration.} A generative AI model (ChatGPT by OpenAI) was used to assist with language editing and to improve readability. It did not generate the underlying mathematical ideas or proofs. All mathematical content remains the sole responsibility of the authors.

\end{document}